\pdfoutput=1
\documentclass{article}

\usepackage[T1]{fontenc}
\usepackage[letterpaper,left=2cm,right=2cm,top=3cm,bottom=3cm]{geometry}

\usepackage{amsmath}
\usepackage{amssymb}
\usepackage{amsthm}
\usepackage{booktabs}
\usepackage{hyperref}

\theoremstyle{plain}
\newtheorem{theorem}{Theorem}[section]
\newtheorem{lemma}[theorem]{Lemma}
\newtheorem{corollary}[theorem]{Corollary}
\newtheorem{proposition}[theorem]{Proposition}

\theoremstyle{definition}
\newtheorem{definition}[theorem]{Definition}

\theoremstyle{remark}
\newtheorem{remark}[theorem]{Remark}

\newcommand{\seqnum}[1]{\href{https://oeis.org/#1}{\underline{#1}}}

\hypersetup{
	pdftitle={Additive Separability, Smirnov-Word Enumeration, and Matrix Rank of Block-Recursive Mappings},
	pdfauthor={Boris Putievskiy},
	pdfkeywords={block-recursive mappings, mixed-radix representations, Moser-de Bruijn sequence, k-regular sequences, additive separability, sum systems, ordered factorizations, Smirnov words, matrix rank}
}

\begin{document}

\title{Additive Separability, Smirnov-Word Enumeration, and Matrix Rank\\[1ex]
	of Block-Recursive Mappings}
	
\author{Boris Putievskiy}
\date{December 30, 2026}
\maketitle

\begin{abstract}
	For a $D$-dimensional real array $G$ of dimensions $b_1 \times \cdots \times b_D$ ($D \ge 2$, $b_i \ge 2$, $B = \prod_{i=1}^D b_i$), let $T_r[G]$ denote the $b_1^r \times \cdots \times b_D^r$ array defined on mixed-radix digit expansions by $T_r[G](\mathbf{n}) = \sum_{s=0}^{r-1} G_{\mathbf{u}_s} B^s$. When the entries of $G$ permute $\{0, 1, \dots, B-1\}$ with $G_{0,\dots,0} = 0$, the family $T_r[G]$ defines a bijection $\mathbb{Z}_{\ge 0}^D \to \mathbb{Z}_{\ge 0}$ whose axial projections are $b_i$-regular modifications of the Moser--de Bruijn sequence, and it recovers $D$-way digit interleaving precisely for the identity hypercube. We characterize $D$-additive separability and its subclass of orthotopic shuffles via a scaling symmetry property, and derive an explicit formula for the number of $D$-additively separable generators by counting $\mathbf{b}$-tiling tuples through ordered factorizations and multivariate Smirnov words. In dimension $D = 2$, a bordered direct-sum reduction yields the exact rank law $\operatorname{rank}(T_r[G]) = \operatorname{rank}(G) + (r-1)\operatorname{rank}(E(G))$ for every $G \in \mathbb{R}^{h \times w}$, where $E(G)$ is the $(h-1)\times(w-1)$ cross-difference matrix; consequently, additive separability of a zero-fixing generator is equivalent to rank invariance ($\operatorname{rank}(T_r[G]) = 2$ for all $r \ge 1$).
\end{abstract}


\medskip


\section{Introduction}
\label{sec:introduction}

Let $D \ge 2$, let $b_1, \dots, b_D \ge 2$ be integers with capacity $B = \prod_{i=1}^D b_i$ and mixed-radix place values $\tilde{b}_i = \prod_{j=i+1}^D b_j$ ($\tilde{b}_D = 1$), and let $G \in \mathbb{R}^{b_1 \times \cdots \times b_D}$. For each recursion level $r \ge 1$, the block-recursive operator $T_r[G] \in \mathbb{R}^{b_1^r \times \cdots \times b_D^r}$ is defined on $\mathbf{n} = (n_1, \dots, n_D) \in \prod_{i=1}^D \mathbb{Z}_{b_i^r}$ by
\[
T_r[G](\mathbf{n}) = \sum_{s=0}^{r-1} G_{\mathbf{u}_s}\, B^s,
\]
where $\mathbf{u}_s = (u_{s,1}, \dots, u_{s,D}) \in \prod_{i=1}^D \mathbb{Z}_{b_i}$ collects the $s$-th base-$b_i$ digits of $n_1, \dots, n_D$. When the entries of $G$ permute $\mathbb{Z}_B = \{0, 1, \dots, B-1\}$ via a permutation $\pi$, we call $G$ a \emph{generator}; then $T_r[G]$ defines a bijection $\prod_{i=1}^D \mathbb{Z}_{b_i^r} \to \mathbb{Z}_{B^r}$ (Proposition~\ref{prop:bijectivity_d_dim}), is equivariant under the hyperoctahedral group $H_D$ when $b_1 = \cdots = b_D = b$ (Proposition~\ref{prop:generalized_digit_wise_transformations} and Corollary~\ref{prop:hyper-isometry}), and stabilizes as $r \to \infty$ to a bijection $T[G]\colon \mathbb{Z}_{\ge 0}^D \to \mathbb{Z}_{\ge 0}$ if and only if $G_{\mathbf{0}} = \pi(0) = 0$ (Proposition~\ref{prop:extension_stability}). This construction extends the recursive square-grid permutations of Tinker~\cite{Tinker2011} to arbitrary dimensions and mixed radices, and extends iterative matrix compounding~\cite{RogersCameronLoly2017} to rectangular matrices and higher-dimensional real tensors.

Our main results are the following.

\begin{enumerate}
	\item \emph{Modified Moser--de Bruijn sequences.}
	For a zero-fixing generator ($\pi(0) = 0$), each axial projection $\mathcal{M}^{(i)}(n) = T[G](n\mathbf{e}_i)$ (where $\mathbf{e}_i$ is the $i$-th standard basis vector) satisfies the recurrence $\mathcal{M}^{(i)}(b_i n + u) = B\,\mathcal{M}^{(i)}(n) + \pi(u\tilde{b}_i)$ and is therefore $b_i$-regular (Proposition~\ref{prop:axis_recurrence}), grows as
	\[
	\mathcal{M}^{(i)}(n) = \Theta\bigl(n^{\log_{b_i} B}\bigr)
	\qquad (1 \le i \le D)
	\]
	(Theorem~\ref{thm:axis_asymptotic_growth}), and has indicator generating function $F_i(x) = \sum_{n \ge 0} x^{\mathcal{M}^{(i)}(n)}$ satisfying the Mahler-type equation $F_i(x) = \bigl(\sum_{u=0}^{b_i-1} x^{\pi(u\tilde{b}_i)}\bigr) F_i(x^B)$ (Proposition~\ref{prop:axis_generating_function}). These sequences extend the classical $2$-regular Moser--de Bruijn sequence \seqnum{A000695}~\cite{AlloucheShallit1992,AlloucheShallit2003} to mixed radices and arbitrary digit permutations.

	\item \emph{Characterization of Z-ordering.}
	For a hypercube ($b_1 = \cdots = b_D = b$), $T_r[G]$ coincides with the $D$-way digit-interleaving map $\mathcal{I}$ (the $D$-dimensional Z-order curve, or Morton code~\cite{Morton1966}) if and only if $\pi$ is the identity (Theorem~\ref{thm:interleaving_equivalence}); in that case $T_r[G](\mathbf{n}) = \sum_{i=1}^D b^{D-i}\mathcal{M}_{b,B}(n_i)$, where $\mathcal{M}_{b,B}$ reads base-$b$ digits in base $B$ (Corollary~\ref{cor:hypercube_decomposition}).

	\item \emph{Additive separability, orthotopic shuffles, and scaling symmetry.}
	The decoupling $T(\mathbf{n}) = \sum_{i=1}^D \mathcal{M}^{(i)}(n_i)$ holds for all $\mathbf{n}$ if and only if $\pi$ is $D$-additively separable, and then every $N \in \mathbb{Z}_{\ge 0}$ has a unique representation $N = \sum_{i=1}^D \mathcal{M}^{(i)}(n_i)$ (Theorem~\ref{thm:global_additivity}); equivalently, $T$ satisfies a unit-square additivity condition in every coordinate plane (Proposition~\ref{prop:planar_additivity}). This generalizes the unique additive representations of Shevelev~\cite{Shevelev2008} ($D = 2$, $b_1 = b_2 = b$, $\pi = \mathrm{id}$). Within the $D$-additively separable permutations, we prove a \emph{generalized scaling symmetry} (Theorem~\ref{thm:D_scaling_symmetry}): if the axis entry set of $G$ equals $\{0, \tilde{b}_i, \dots, (b_i-1)\tilde{b}_i\}$ on $D - 1$ axes, then the same holds on the remaining axis, and this condition characterizes the subclass of orthotopic shuffles, obtained by permuting the mixed-radix digits of each axis separately (Proposition~\ref{prop:D_equivalence_shuffle}).

	\item \emph{Smirnov-word enumeration of $\mathbf{b}$-tiling tuples.}
	Each $D$-additively separable permutation corresponds bijectively to a $\mathbf{b}$-tiling tuple $(\mathcal{V}_1, \dots, \mathcal{V}_D)$, $|\mathcal{V}_i| = b_i$, $\mathcal{V}_1 \oplus \cdots \oplus \mathcal{V}_D = \mathbb{Z}_B$, together with zero-first listings of each $\mathcal{V}_i$ (Lemma~\ref{lem:axis_tiling_D}); this reduces the enumeration to the number $q(\mathbf{b})$ of $\mathbf{b}$-tiling tuples, which are the sum systems of Huxley, Lettington, and Schmidt~\cite{HuxleyLettingtonSchmidt2019}. Combining their structure theorem~\cite[Theorem~6.7]{HuxleyLettingtonSchmidt2019} with an inductive uniqueness argument for joint ordered factorizations (Theorem~\ref{thm:hls_sum_system_factorization}), we obtain
	\[
	q(\mathbf{b}) = \sum_{\mathbf{k} \in \mathbb{Z}_{>0}^D} \mathcal{N}(\mathbf{k}) \prod_{i=1}^D \beta_{k_i}(b_i)
	\]
	(Theorem~\ref{thm:enumeration_d_dim_canonical}), where $\beta_k(n)$ counts ordered factorizations of $n$ into $k$ factors $\ge 2$ and $\mathcal{N}(\mathbf{k})$ counts Smirnov words with letter multiplicities $\mathbf{k}$~\cite[Example~III.24]{Flajolet2009}. This reformulates the divisor-function count of Lettington and Schmidt~\cite{LettingtonSchmidt2020} by separating the axial factorizations from the interleaving of factors, recovers the sharp bound $q(\mathbf{b}) \ge D!$ with equality if and only if every $b_i$ is prime (Corollary~\ref{cor:prime_dimension_bound}), gives $q(b,b) = 2\,a(b)$ with $a$ the OEIS sequence \seqnum{A273013}, and establishes a strict four-level hierarchy from orthotopic shuffles up to all permutations of $\mathbb{Z}_B$ (Section~\ref{sec:generator_hierarchy}).

	\item \emph{Exact rank law in dimension $D = 2$.}
	For any real matrix $G \in \mathbb{R}^{h \times w}$ ($h, w \ge 2$), let $E(G)$ be the $(h-1)\times(w-1)$ interaction (cross-difference) matrix with entries $E(G)_{u,v} = G_{u,v} - G_{u,0} - G_{0,v} + G_{0,0}$. Reducing $T_r[G]$ by Kronecker transformations to a bordered direct sum (Lemmas~\ref{lem:bordered_sum} and~\ref{lem:reduction}), we prove
	\[
	\operatorname{rank}\bigl(T_r[G]\bigr) = \operatorname{rank}(G) + (r - 1)\operatorname{rank}\bigl(E(G)\bigr)
	\qquad \text{for all } r \ge 1
	\]
	(Theorem~\ref{thm:exact_rank}), extending the single-step square compounding analysis of~\cite{RogersCameronLoly2017} to arbitrary $r$-fold compounds of rectangular real matrices. Consequently, $\operatorname{rank}(G) \le \operatorname{rank}(T_r[G]) \le r\operatorname{rank}(G)$ (Corollary~\ref{cor:rank_bounds}), and for zero-fixing generators additive separability is equivalent to rank invariance, $\operatorname{rank}(T_r[G]) = 2$ for all $r \ge 1$ (Corollary~\ref{cor:sep_rank_invariance}). For $D \ge 3$, the same law governs every matricization of $T_r[G]$ (Remark~\ref{rem:matricization}).
\end{enumerate}

The paper is organized as follows. Section~\ref{sec:block_recursive_operator} defines $T_r[G]$ and establishes bijectivity, symmetries, and extension stability. Section~\ref{sec:axis_additive} treats axis sequences and additive separability, Section~\ref{sec:orthotopic_shuffles} orthotopic shuffles, Section~\ref{sec:enumeration_d_dim} the enumeration, Section~\ref{sec:identity_hypercube} the identity hypercube, and Section~\ref{sec:rank_2d} the rank law.

\paragraph{Notation.} The set of all
integers is denoted by \(\mathbb Z\), the set of nonnegative integers by
\(\mathbb Z_{\ge 0}\), and the set of positive integers by
\(\mathbb Z_{>0}\). For any positive integer \(m\), we define
\(\mathbb Z_m=\{0,1,\dots,m-1\}\), and for \(x\in\mathbb Z\) we write
\(x \bmod m = x - m\lfloor x/m\rfloor \in \mathbb Z_m\) for the least
nonnegative residue of \(x\) modulo \(m\) (acting componentwise on integer
vectors). The cardinality of a finite set \(X\) is denoted by \(|X|\), and the disjoint union of sets by \(\sqcup\). The Cartesian product of a set \(X\) with itself \(k\) times, representing the set of ordered \(k\)-tuples with entries in \(X\), is denoted by \(X^k\). For subsets \(A_1,\dots,A_D \subseteq \mathbb Z\) (\(D\ge2\)), we write
\(S = A_1 \oplus \cdots \oplus A_D\) and call \(S\) the direct sum of \(A_1,\dots,A_D\) if the addition map \((a_1,\dots,a_D) \mapsto a_1 + \cdots + a_D\), with addition taken
in~\(\mathbb Z\), is a bijection from \(A_1 \times \cdots \times A_D\)
onto \(S\); equivalently, every element of \(S\) has a unique
representation \(a_1 + \cdots + a_D\) with \(a_i \in A_i\). 
The field of real numbers is denoted by \(\mathbb R\), and the rank of a matrix is understood to mean its rank over \(\mathbb R\). The all-ones matrix (or tensor) is denoted by \(J\), with a subscript indicating its dimensions when required (and \(J_{1\times\cdots\times1}=1\)); \(\mathbf 1_n\) is the all-ones column vector of length \(n\). In matrix computations rows and columns are indexed from \(0\), and \(\mathbf e_0=(1,0,\dots,0)^T\) denotes the first standard basis vector of the appropriate dimension (not to be confused with the axis vectors \(\mathbf e_1,\dots,\mathbf e_D\in\mathbb Z^D\)). The Kronecker product of matrices is denoted by \(\otimes\), and for \(k\in\mathbb Z_{\ge 0}\), \(Y^{\otimes k}\) denotes the \(k\)-fold Kronecker power of a matrix \(Y\), with the convention \(Y^{\otimes 0}=1\). For $D$-dimensional tensors $A$ of dimensions $a_1 \times \cdots \times a_D$ and $C$ of dimensions $c_1 \times \cdots \times c_D$, their Kronecker product $A \otimes C$ has dimensions $a_1 c_1 \times \cdots \times a_D c_D$ and entries
\[
(A\otimes C)_{i_1c_1+j_1,\,\dots,\,i_Dc_D+j_D}=A_{i_1,\dots,i_D}\,C_{j_1,\dots,j_D}, \qquad 0\le i_k<a_k,\ 0\le j_k<c_k.
\]
Integer sequences are referred to by their
A-numbers as cataloged in the On-Line Encyclopedia of Integer Sequences~\cite{OEIS}.

\section{The $D$-Dimensional Block-Recursive Operator}
\label{sec:block_recursive_operator}

\subsection{Generator Orthotope and Kronecker Recurrence}
\label{subsec:mapping_definition}

Let $D \ge 2$, let $b_i \ge 2$ be integer side lengths for $i \in \{1, \dots, D\}$, and
let $B = \prod_{i=1}^D b_i$ denote the capacity of a $D$-dimensional
tensor $G \in \mathbb{R}^{b_1 \times \cdots \times b_D}$.

For any local coordinate vector \( \mathbf{u} = (u_1, \dots, u_D) \in \prod_{i=1}^D \mathbb{Z}_{b_i} \),
we define the lexicographical index \( \mathcal{L}(\mathbf{u}) \) via the
vector of place values \( \tilde{\mathbf{b}} = (\tilde{b}_1, \dots, \tilde{b}_D) \):
\begin{equation}
	\label{eq:lex_index}
	\mathcal{L}(\mathbf{u}) = \mathbf{u} \cdot \tilde{\mathbf{b}} = \sum_{i=1}^D u_i \tilde{b}_i,
	\quad \text{where } \tilde{b}_i = \prod_{j=i+1}^D b_j \quad (\tilde{b}_D = 1).
\end{equation}

For a fixed recursion level $r \ge 1$ and $\mathbf{n} = (n_1, \dots, n_D) \in \prod_{i=1}^D \mathbb{Z}_{b_i^r}$,
each coordinate $n_i$ is expanded in its corresponding base $b_i$:
\begin{equation}
	\label{eq:d_dim_coord_expansion}
	n_i = \sum_{s=0}^{r-1} u_{s,i} b_i^s, \quad \text{where } u_{s,i} \in \mathbb{Z}_{b_i}.
\end{equation}
For each significance level $s \in \mathbb{Z}_r$, this defines a local
coordinate vector $\mathbf{u}_s = (u_{s,1}, u_{s,2}, \dots, u_{s,D})$.

\begin{definition}[Block-Recursive Mapping]
	\label{def:recursive_mapping}
	Let $G \in \mathbb{R}^{b_1 \times \cdots \times b_D}$ and $r \ge 1$. The recursive tensor $T_r[G]$ of dimensions $b_1^r \times \cdots \times b_D^r$ is defined by
	\begin{equation}
		\label{eq:d_dim_recursive_mapping}
		T_r[G](\mathbf{n}) = \sum_{s=0}^{r-1} G_{\mathbf{u}_s} B^s,
	\end{equation}
	where $\mathbf{u}_s$ is the $s$-th digit vector of $\mathbf{n}$. We call $G$ a \emph{generator} (or \emph{generator orthotope} / \emph{generator tensor}) if its entries are a permutation $\pi$ of $\mathbb{Z}_B$, $G_{\mathbf{u}} = \pi(\mathcal{L}(\mathbf{u}))$; then, with $m_s = \pi(\mathcal{L}(\mathbf{u}_s))$,~\eqref{eq:d_dim_recursive_mapping} reads
	\begin{equation}
		\label{eq:d_dim_base_reconstruction}
		T_r[G](\mathbf{n}) = \sum_{s=0}^{r-1} m_s B^s = \sum_{s=0}^{r-1} \pi(\mathcal{L}(\mathbf{u}_s)) B^s,
	\end{equation}
	so $\mathbf{m} = (m_{r-1}, \dots, m_0)$ is the base-$B$ digit vector of $T_r[G](\mathbf{n})$, and the entries of $T_r[G]$ form a permutation of $\mathbb{Z}_{B^r}$ (Proposition~\ref{prop:bijectivity_d_dim}).
\end{definition}

\noindent Throughout, $G$ denotes an arbitrary tensor in $\mathbb{R}^{b_1 \times \cdots \times b_D}$ unless it is explicitly called a generator.

For any recursion level $r \ge 2$, the $D$-dimensional recursive tensor $T_r = T_r[G]$ (with $T_1 = G$) decomposes into a $b_1^{r-1} \times \cdots \times b_D^{r-1}$ array of blocks of dimensions $b_1 \times \cdots \times b_D$. Since
\begin{equation*}
	T_{r-1} \otimes J_{b_1 \times \cdots \times b_D} = \left[ T_{r-1}\left( \left\lfloor \frac{n_1}{b_1} \right\rfloor, \dots, \left\lfloor \frac{n_D}{b_D} \right\rfloor \right) \right]_{\mathbf{n}},
\end{equation*}
where $J$ is the $D$-dimensional all-ones tensor of the specified dimensions (with the convention $J_{1 \times \cdots \times 1} = 1$), separating the $s = 0$ term in~\eqref{eq:d_dim_recursive_mapping} yields the tensor and entry-wise recurrences
\begin{equation}
	\label{eq:d_dim_kronecker}
	T_r = B(T_{r-1} \otimes J_{b_1 \times \cdots \times b_D}) + J_{b_1^{r-1} \times \cdots \times b_D^{r-1}} \otimes G,
\end{equation}
\begin{equation}
	\label{eq:d_dim_scalar_recurrence}
	T_r(\mathbf{n}) = B \cdot T_{r-1}\left( \left\lfloor \frac{\mathbf{n}}{\mathbf{b}} \right\rfloor \right) + G_{\mathbf{n} \bmod \mathbf{b}}, \quad \mathbf{n} \in \prod_{i=1}^D \mathbb{Z}_{b_i^r},
\end{equation}
where floor and modulo operations with respect to $\mathbf{b} = (b_1, \dots, b_D)$ are applied component-wise, and $G_{\mathbf{n} \bmod \mathbf{b}} = \pi(\mathcal{L}(\mathbf{n} \bmod \mathbf{b}))$ when $G$ is a generator. Unrolling~\eqref{eq:d_dim_kronecker} from $T_1 = G$ gives the closed Kronecker form
\begin{equation}
	\label{eq:d_dim_kronecker_form}
	T_r = \sum_{s=0}^{r-1} B^s\, J_{b_1^{\,r-1-s} \times \cdots \times b_D^{\,r-1-s}} \otimes G \otimes J_{b_1^{\,s} \times \cdots \times b_D^{\,s}}.
\end{equation}
By~\eqref{eq:d_dim_scalar_recurrence}, every aligned $b_1 \times \cdots \times b_D$ block of $T_r[G]$ is a translate of $G$ by a constant multiple of $B$.

\subsection{Bijectivity and Algebraic Symmetries}
\label{subsec:algebraic_properties}

The following proposition establishes that $T_r[G]$ defines a coordinate bijection whenever $G$ is a generator.

\begin{proposition}[Bijectivity in Dimension $D$]
	\label{prop:bijectivity_d_dim}
	Let $G$ be a $D$-dimensional generator of dimensions $b_1 \times \cdots \times b_D$ and capacity $B = \prod_{i=1}^D b_i$. For any recursion level $r \ge 1$, the recursive mapping
	\[
	T_r[G]\colon \prod_{i=1}^D \mathbb{Z}_{b_i^r} \to \mathbb{Z}_{B^r}
	\]
	is a bijection.
\end{proposition}

\begin{proof}
	By uniqueness of the base-$b_i$ expansions~\eqref{eq:d_dim_coord_expansion}, the map $\mathbf{n} \mapsto (\mathbf{u}_s)_{s=0}^{r-1}$ is a bijection from $\prod_{i=1}^D \mathbb{Z}_{b_i^r}$ onto $\bigl(\prod_{i=1}^D \mathbb{Z}_{b_i}\bigr)^r$. Since the mixed-radix map $\mathcal{L}\colon \prod_{i=1}^D \mathbb{Z}_{b_i} \to \mathbb{Z}_B$ in~\eqref{eq:lex_index} is a bijection and $\pi$ is a permutation of $\mathbb{Z}_B$, the map $\mathbf{u} \mapsto \pi(\mathcal{L}(\mathbf{u}))$ is a bijection from $\prod_{i=1}^D \mathbb{Z}_{b_i}$ onto $\mathbb{Z}_B$, so $(\mathbf{u}_s)_{s=0}^{r-1} \mapsto (m_s)_{s=0}^{r-1}$ with $m_s = \pi(\mathcal{L}(\mathbf{u}_s))$ is a bijection onto $\mathbb{Z}_B^r$. Finally, by uniqueness of the base-$B$ expansion, the reconstruction~\eqref{eq:d_dim_base_reconstruction}, $(m_{r-1}, \dots, m_0) \mapsto \sum_{s=0}^{r-1} m_s B^s$, is a bijection from $\mathbb{Z}_B^r$ onto $\mathbb{Z}_{B^r}$. As a composition of three bijections, $T_r[G]$ is a bijection.
\end{proof}

Thus $T_r[G]$ is a mixed-radix generalization of Z-order indexing, which is recovered when $G$ is a hypercube and $\pi$ is the identity permutation (Section~\ref{sec:identity_hypercube}).

The next proposition characterizes the behavior of $T_r[G]$ under affine rescaling and, in the hypercubical case, under coordinate isometries.

\begin{proposition}[Generalized Digit-Wise Transformations]
	\label{prop:generalized_digit_wise_transformations}
	Let \(G \in \mathbb{R}^{b_1 \times \cdots \times b_D}\) be a \(D\)-dimensional tensor of capacity \(B = \prod_{i=1}^D b_i\), and let \(T_r[G]\) be its recursive tensor of dimensions \(b_1^r \times \cdots \times b_D^r\). Then, for every recursion level \(r \ge 1\):
	\begin{enumerate}
		\item {Affine rescaling.}
		For any \(a, c \in \mathbb{R}\), define
		\[
		G' = aG + cJ_{b_1 \times \cdots \times b_D},
		\]
		where \(J_{b_1 \times \cdots \times b_D}\) is the all-ones tensor of the same dimensions as \(G\). Then
		\[
		T_r[G'] = aT_r[G] + c\,\frac{B^r-1}{B-1}\, J_{b_1^r \times \cdots \times b_D^r}.
		\]
		
		\item {Isometric correspondence in the hypercubical case.}
		Assume $b_1=\cdots=b_D=b$. Let $H_D$ be the hyperoctahedral group, the symmetry group of the $D$-cube, of order $2^DD!$; it acts on the local digit cube $\mathbb Z_b^D$ and is generated by the coordinate transpositions $\theta_{ij}$ (swapping $u_i$ and $u_j$) and the reversals $\eta_i\colon u_i\mapsto b-1-u_i$. For $\phi\in H_D$ let $\phi_r$ be the isometry of the global cube $\mathbb Z_{b^r}^D$ given by the same signed permutation, i.e.\ generated by $\theta_{ij,r}\colon(n_i,n_j)\mapsto(n_j,n_i)$ and $\eta_{i,r}\colon n_i\mapsto b^r-1-n_i$. Define $(\phi(G))_{\mathbf u}=G_{\phi(\mathbf u)}$ (a right action of $H_D$ on tensors; for the left action $(\phi(G))_{\mathbf u}=G_{\phi^{-1}(\mathbf u)}$, the pointwise identity below holds with $\phi_r^{-1}$ in place of $\phi_r$, and Corollary~\ref{prop:hyper-isometry} holds unchanged when the same convention is used on both sides). Then $\phi_r$ acts digit-wise: if $\mathbf n$ has local digit vectors $\mathbf u_0,\dots,\mathbf u_{r-1}$, then $\phi_r(\mathbf n)$ has local digit vectors $\phi(\mathbf u_0),\dots,\phi(\mathbf u_{r-1})$. Consequently
		\[
		T_r[G](\phi_r(\mathbf n))=T_r[\phi(G)](\mathbf n)
		\qquad\text{for all }\mathbf n\in\mathbb Z_{b^r}^D .
		\]
	\end{enumerate}
\end{proposition}

\begin{proof}
	\emph{(1) Affine rescaling.} The recursive tensor has the digit expansion \(T_r[G](\mathbf{n}) = \sum_{s=0}^{r-1} B^s G_{\mathbf{u}_s}\), where \(\mathbf{u}_s\) is the local digit vector of \(\mathbf{n}\) at significance level \(s\). If \(G' = aG + cJ_{b_1 \times \cdots \times b_D}\), then \(G'_{\mathbf{u}_s} = aG_{\mathbf{u}_s} + c\), and linearity of summation gives
	\[
	T_r[G'](\mathbf{n}) = \sum_{s=0}^{r-1} B^s (aG_{\mathbf{u}_s} + c) = a T_r[G](\mathbf{n}) + c \sum_{s=0}^{r-1} B^s = aT_r[G](\mathbf{n}) + c\,\frac{B^r-1}{B-1},
	\]
	which yields the stated tensor identity.
	
	\emph{(2) Isometric correspondence.} It suffices to verify the digit-wise property on generators of $H_D$, since compositions of digit-wise maps are digit-wise and $\phi\mapsto\phi_r$ is a group homomorphism. For $\theta_{ij,r}$ this is immediate: swapping $n_i=\sum_su_{s,i}b^s$ and $n_j=\sum_su_{s,j}b^s$ swaps the $i$-th and $j$-th entries of every $\mathbf u_s$. For $\eta_{i,r}$, writing $b^r-1=\sum_{s=0}^{r-1}(b-1)b^s$ gives
	\[
	b^r-1-n_i=\sum_{s=0}^{r-1}(b-1-u_{s,i})\,b^s ,
	\]
	and by uniqueness of the base-$b$ expansion the $i$-th digit of $\mathbf u_s$ is replaced by $b-1-u_{s,i}$ while the other digits are unchanged, i.e.\ $\mathbf u_s\mapsto\eta_i(\mathbf u_s)$. Hence $\phi_r$ acts digit-wise for every $\phi\in H_D$, and
	\[
	T_r[G](\phi_r(\mathbf n))=\sum_{s=0}^{r-1}B^sG_{\phi(\mathbf u_s)}
	=\sum_{s=0}^{r-1}B^s(\phi(G))_{\mathbf u_s}=T_r[\phi(G)](\mathbf n). \qedhere
	\]
\end{proof}

\begin{corollary}[Isometry Equivariance]
	\label{prop:hyper-isometry}
	Let $b_1=\cdots=b_D=b$ and $\phi\in H_D$, and let $\phi$ act on $b^r\times\cdots\times b^r$ tensors through $\phi_r$, i.e.\ $(\phi(A))_{\mathbf n}=A_{\phi_r(\mathbf n)}$. Then $\phi(T_r[G]) = T_r[\phi(G)]$ for every $G\in\mathbb R^{b\times\cdots\times b}$ and every $r\ge1$.
\end{corollary}

\subsection{Extension Stability and the Zero-Fixing Condition}
\label{subsec:extension_stability}

Because the grids $\prod_{i=1}^D \mathbb{Z}_{b_i^r}$ nest inside $\prod_{i=1}^D \mathbb{Z}_{b_i^{r+1}}$, extending $T_r[G]$ to a single mapping on the infinite domain $\mathbb{Z}_{\ge 0}^D$ requires that the value $T_r[G](\mathbf{n})$ be independent of the recursion level $r$ once $b_i^r > n_i$ for all $i \in \{1, \dots, D\}$. We call this property \emph{extension stability}:
\[
T_{r+1}[G](\mathbf{n}) = T_r[G](\mathbf{n})
\qquad \text{for all } r \ge 1 \text{ and all } \mathbf{n} \in \prod_{i=1}^D \mathbb{Z}_{b_i^r}.
\]
In positional terms, extension stability means that $T_r[G](\mathbf{n})$ is invariant under padding the base-$b_i$ expansions of $n_1, \dots, n_D$ with leading zeros.

\begin{proposition}[Extension Stability]
	\label{prop:extension_stability}
	Let $G \in \mathbb{R}^{b_1 \times \cdots \times b_D}$. The family of mappings $T_r[G]$ satisfies extension stability if and only if $G_{\mathbf{0}} = 0$ (or, when $G$ is a generator defined by $\pi$, if and only if $\pi(0) = 0$).
\end{proposition}

\begin{proof}
	For any $\mathbf{n} \in \prod_{i=1}^D \mathbb{Z}_{b_i^r}$, its base-$b_i$ expansions of length $r+1$ are obtained by appending the leading digit vector $\mathbf{u}_r = \mathbf{0}$. By~\eqref{eq:d_dim_recursive_mapping},
	\[
	T_{r+1}[G](\mathbf{n}) = \sum_{s=0}^{r} G_{\mathbf{u}_s} B^s = T_r[G](\mathbf{n}) + G_{\mathbf{0}} B^r.
	\]
	Hence $T_{r+1}[G](\mathbf{n}) = T_r[G](\mathbf{n})$ holds for all $r \ge 1$ and all $\mathbf{n} \in \prod_{i=1}^D \mathbb{Z}_{b_i^r}$ if and only if $G_{\mathbf{0}} = 0$. When $G$ is a generator, $G_{\mathbf{0}} = \pi(\mathcal{L}(\mathbf{0})) = \pi(0)$.
\end{proof}

Henceforth, when working on the infinite domain $\mathbb{Z}_{\ge 0}^D$, we assume $G_{\mathbf{0}} = 0$ (and $\pi(0) = 0$ for generators) unless otherwise specified. Under this condition, $T_r[G](\mathbf{n})$ is independent of $r$ for all sufficiently large $r$, defining a global mapping $T[G]\colon \mathbb{Z}_{\ge 0}^D \to \mathbb{R}$, which we write simply as $T(\mathbf{n})$ when $G$ is fixed by context. When $G$ is a generator with $\pi(0) = 0$, the global mapping $T[G]\colon \mathbb{Z}_{\ge 0}^D \to \mathbb{Z}_{\ge 0}$ is a bijection: any two points of $\mathbb{Z}_{\ge 0}^D$ lie in a common finite grid $\prod_{i=1}^D \mathbb{Z}_{b_i^r}$ on which $T_r[G]$ is injective (Proposition~\ref{prop:bijectivity_d_dim}), and every $N \in \mathbb{Z}_{\ge 0}$ lies in $\mathbb{Z}_{B^r} = T_r[G]\bigl(\prod_{i=1}^D \mathbb{Z}_{b_i^r}\bigr)$ for sufficiently large $r$.

\section{Axis Sequences and Additive Separability}
\label{sec:axis_additive}

Throughout this section, $G$ denotes a $D$-dimensional generator of dimensions $b_1 \times \cdots \times b_D$ and capacity $B = \prod_{i=1}^D b_i$ defined by a permutation $\pi$ of $\mathbb{Z}_B$ satisfying $\pi(0) = 0$. By Propositions~\ref{prop:bijectivity_d_dim} and~\ref{prop:extension_stability}, this defines a global bijection $T[G]\colon \mathbb{Z}_{\ge 0}^D \to \mathbb{Z}_{\ge 0}$, which we write simply as $T(\mathbf{n})$.

\subsection{Axis Projections as Modifications of the Moser--de Bruijn Sequence}
\label{subsec:axis_sequences}

For each axis $i \in \{1, \dots, D\}$, the \emph{$i$-th axis sequence} $\mathcal{M}^{(i)}(n_i) = T(n_i \mathbf{e}_i)$ is obtained by setting all coordinates except $n_i$ to zero. Expanding $n_i = \sum_{s \ge 0} u_{s,i} b_i^s$ in base $b_i$ (with $u_{s,i} \in \mathbb{Z}_{b_i}$) and using $\pi(0) = 0$ and $\mathcal{L}(u_{s,i} \mathbf{e}_i) = u_{s,i}\tilde{b}_i$ from~\eqref{eq:lex_index}, we obtain
\begin{equation}
	\label{eq:d_dim_axis_seq}
	\mathcal{M}^{(i)}(n_i)
	= \sum_{s \ge 0} \pi\bigl(\mathcal{L}(u_{s,i} \mathbf{e}_i)\bigr) B^s
	= \sum_{s \ge 0} \pi(u_{s,i} \tilde{b}_i) B^s,
\end{equation}
where $\mathbf{e}_i$ denotes the $i$-th standard basis vector in $\mathbb{Z}^D$. We regard these sequences as modifications of the classical Moser--de Bruijn sequence~\seqnum{A000695}.

\begin{proposition}[Axis Determination]
	\label{prop:axis_determination}
	For each $i \in \{1, \dots, D\}$, the $i$-th axis sequence $\mathcal{M}^{(i)}(n_i)$ is uniquely determined by the $i$-th axis of the generator, $\bigl(\pi(u \tilde{b}_i)\bigr)_{u \in \mathbb{Z}_{b_i}}$.
\end{proposition}

\begin{proof}
	This follows directly from~\eqref{eq:d_dim_axis_seq}: since $u_{s,i} \in \mathbb{Z}_{b_i}$, $\mathcal{M}^{(i)}(n_i)$ evaluates $\pi$ only at the $i$-th axis indices $\{u \tilde{b}_i : u \in \mathbb{Z}_{b_i}\}$.
\end{proof}

Consequently, the values of $\pi$ away from the coordinate axes (where at least two components of $\mathbf{u}$ are nonzero) have no influence on the axis sequences.

If the $i$-th axis satisfies $\pi(u \tilde{b}_i) = u \tilde{b}_i$ for all $u \in \mathbb{Z}_{b_i}$, then~\eqref{eq:d_dim_axis_seq} reduces to
\[
\mathcal{M}^{(i)}(n_i) = \tilde{b}_i \sum_{s \ge 0} u_{s,i} B^s = \tilde{b}_i\, \mathcal{M}_{b_i, B}(n_i),
\]
where, for any integers $2 \le b < B$, $\mathcal{M}_{b,B}(n) = \sum_{s \ge 0} u_s B^s$ (with $n = \sum_{s \ge 0} u_s b^s$, $u_s \in \mathbb{Z}_b$) is the $(b, B)$-digit reinterpretation that expands $n$ in source base $b$ and evaluates those digits in destination base $B$. The classical Moser--de Bruijn sequence~\seqnum{A000695} is $\mathcal{M}_{2,4}(n)$, corresponding to $D = 2$, $b_1 = b_2 = 2$, and $\pi = \mathrm{id}$.

The classical Moser--de Bruijn sequence satisfies linear recurrences characteristic of a $2$-regular sequence~\cite{AlloucheShallit2003}:
\[
M(0) = 0, \qquad M(2n) = 4M(n), \qquad M(2n+1) = 4M(n) + 1.
\]
We establish the analogous relations for every axis sequence $\mathcal{M}^{(i)}$.

\begin{proposition}[Recurrence Relations and $b_i$-Regularity]
	\label{prop:axis_recurrence}
	Let $b_1, \dots, b_D \ge 2$, $B = \prod_{j=1}^D b_j$, and let $\pi$ be a permutation of $\mathbb{Z}_B$ with $\pi(0) = 0$. For each axis $i \in \{1, \dots, D\}$, the axis sequence $\mathcal{M}^{(i)}$ satisfies
	\begin{equation}
		\label{eq:d_dim_axis_rec}
		\mathcal{M}^{(i)}(0) = 0, \qquad
		\mathcal{M}^{(i)}(b_i n + u) = B\,\mathcal{M}^{(i)}(n) + \pi(u \tilde{b}_i)
		\qquad \text{for all } n \in \mathbb{Z}_{\ge 0},\; u \in \mathbb{Z}_{b_i}.
	\end{equation}
	In particular, $\mathcal{M}^{(i)}$ is a $b_i$-regular sequence.
\end{proposition}

\begin{proof}
	That $\mathcal{M}^{(i)}(0) = 0$ follows from $\pi(0) = 0$. Writing $n = \sum_{s \ge 0} u_s b_i^s$ with $u_s \in \mathbb{Z}_{b_i}$, appending the least significant base-$b_i$ digit $u \in \mathbb{Z}_{b_i}$ gives $b_i n + u = u + \sum_{s \ge 0} u_s b_i^{s+1}$. Substituting into~\eqref{eq:d_dim_axis_seq} yields
	\[
	\mathcal{M}^{(i)}(b_i n + u)
	= \pi(u \tilde{b}_i) + \sum_{s \ge 0} \pi(u_s \tilde{b}_i) B^{s+1}
	= B\,\mathcal{M}^{(i)}(n) + \pi(u \tilde{b}_i).
	\]
	Iterating~\eqref{eq:d_dim_axis_rec} shows by induction on $e \ge 0$ that $\mathcal{M}^{(i)}(b_i^e n + j) = B^e \mathcal{M}^{(i)}(n) + \mathcal{M}^{(i)}(j)$ for every $0 \le j < b_i^e$. Hence every sequence in the $b_i$-kernel of $\mathcal{M}^{(i)}$ lies in the $\mathbb{Z}$-module spanned by $\mathcal{M}^{(i)}$ and the constant sequence $1$, so $\mathcal{M}^{(i)}$ is $b_i$-regular~\cite{AlloucheShallit1992,AlloucheShallit2003}.
\end{proof}

Equivalently, substituting the quotient $\lfloor n/b_i \rfloor$ and remainder $n \bmod b_i$ into~\eqref{eq:d_dim_axis_rec} yields
\[
\mathcal{M}^{(i)}(n) = B\,\mathcal{M}^{(i)}\!\left(\left\lfloor \frac{n}{b_i} \right\rfloor\right) + \pi\bigl((n \bmod b_i)\tilde{b}_i\bigr),
\]
the one-dimensional counterpart of~\eqref{eq:d_dim_scalar_recurrence}. When $b_i = b_j = b$, the axis sequences $\mathcal{M}^{(i)}$ and $\mathcal{M}^{(j)}$ are related by the base-$B$ digit substitution $\psi_{ij}\bigl(\pi(u \tilde{b}_i)\bigr) = \pi(u \tilde{b}_j)$ applied term by term to the base-$B$ expansion of $\mathcal{M}^{(i)}(n)$.

\begin{theorem}[Asymptotic Growth of Axis Sequences]
	\label{thm:axis_asymptotic_growth}
	Let $b_1, \dots, b_D \ge 2$, $B = \prod_{j=1}^D b_j$, and let $\pi$ be a permutation of $\mathbb{Z}_B$ with $\pi(0) = 0$. For each axis $i \in \{1, \dots, D\}$, the $i$-th axis sequence $\mathcal{M}^{(i)}(n)$ satisfies
	\[
	\mathcal{M}^{(i)}(n) = \Theta(n^{\alpha_i}),
	\qquad \text{where } \alpha_i = \log_{b_i} B.
	\]
\end{theorem}

\begin{proof}
	Fix $i \in \{1, \dots, D\}$, and let $n \in \mathbb{Z}_{>0}$ be represented in base $b_i$ with $r \ge 1$ digits, so that $b_i^{r-1} \le n < b_i^r$ and the most significant digit satisfies $u_{r-1,i} \neq 0$. Define the digit extremal constants
	\[
	c_{i,+} = \max_{0 \le u \le b_i - 1} \pi(u \tilde{b}_i),
	\qquad
	c_{i,-} = \min_{1 \le u \le b_i - 1} \pi(u \tilde{b}_i).
	\]
	Since $b_i \ge 2$, $\pi$ is a permutation of $\mathbb{Z}_B$ with $\pi(0) = 0$, and $u \tilde{b}_i \neq 0$ for $1 \le u \le b_i - 1$, the minimum nonzero value satisfies $c_{i,-} > 0$.
	
	For the upper bound, summing the geometric series gives
	\[
	\mathcal{M}^{(i)}(n) \le c_{i,+} \sum_{s=0}^{r-1} B^s < \frac{c_{i,+}}{B-1} B^r.
	\]
	Since $B = b_i^{\alpha_i}$, we have $B^r = (b_i^r)^{\alpha_i}$. From $b_i^{r-1} \le n$, it follows that $b_i^r \le b_i n$, and thus
	\[
	\mathcal{M}^{(i)}(n) < \frac{c_{i,+}}{B-1} (b_i n)^{\alpha_i} = \left(\frac{c_{i,+}\, B}{B-1}\right) n^{\alpha_i} = \mathcal{O}(n^{\alpha_i}).
	\]
	
	For the lower bound, isolating the contribution of the most significant digit $u_{r-1,i} \neq 0$ gives
	\[
	\mathcal{M}^{(i)}(n) \ge \pi(u_{r-1,i} \tilde{b}_i) B^{r-1} \ge c_{i,-} B^{r-1}.
	\]
	Using $B = b_i^{\alpha_i}$ and $b_i^{r-1} > n/b_i$ (from $n < b_i^r$), we obtain
	\[
	\mathcal{M}^{(i)}(n) > c_{i,-} \left(\frac{n}{b_i}\right)^{\alpha_i} = \left(\frac{c_{i,-}}{B}\right) n^{\alpha_i} = \Omega(n^{\alpha_i}).
	\]
	Combining these bounds yields $\mathcal{M}^{(i)}(n) = \Theta(n^{\alpha_i})$ with $\alpha_i = \log_{b_i} B$.
\end{proof}

\begin{corollary}[Growth for Hypercubical Generators]
	\label{cor:hypercube_axis_growth}
	Let $G$ be a $D$-dimensional hypercubical generator of side length $b$ and capacity $B = b^D$ defined by a permutation $\pi$ of $\mathbb{Z}_B$ with $\pi(0) = 0$. Then all axial growth exponents coincide, $\alpha_1 = \cdots = \alpha_D = \log_b(b^D) = D$, and
	\[
	\mathcal{M}^{(i)}(n) = \Theta(n^D)
	\qquad \text{for every } i \in \{1, \dots, D\}.
	\]
\end{corollary}

The modified axis sequences retain the generating-function structure of the classical Moser--de Bruijn sequence.

\begin{proposition}[Infinite Product and Mahler-Type Functional Equation]
	\label{prop:axis_generating_function}
	Let $b_1, \dots, b_D \ge 2$, $B = \prod_{j=1}^D b_j$, and let $\pi$ be a permutation of $\mathbb{Z}_B$ with $\pi(0) = 0$. For each axis $i \in \{1, \dots, D\}$, the series $F_i(x) = \sum_{n=0}^{\infty} x^{\mathcal{M}^{(i)}(n)}$ is the generating function of the image set $\mathcal{M}^{(i)}(\mathbb{Z}_{\ge 0})$, admits the infinite product factorization
	\begin{equation}
		\label{eq:d_dim_axis_gf}
		F_i(x) = \prod_{s=0}^{\infty} \left( \sum_{u=0}^{b_i - 1} x^{\pi(u \tilde{b}_i) B^s} \right)
	\end{equation}
	both as a formal power series in $\mathbb{Z}[[x]]$ and as a convergent analytic product for $|x| < 1$, and satisfies the Mahler-type functional equation
	\begin{equation}
		\label{eq:d_dim_axis_mahler}
		F_i(x) = \left( \sum_{u=0}^{b_i - 1} x^{\pi(u \tilde{b}_i)} \right) F_i(x^B).
	\end{equation}
\end{proposition}

\begin{proof}
	Because $T\colon \mathbb{Z}_{\ge 0}^D \to \mathbb{Z}_{\ge 0}$ is bijective, its restriction $\mathcal{M}^{(i)}(n) = T(n\mathbf{e}_i)$ is injective, so $F_i(x)$ is the indicator generating function of $\mathcal{M}^{(i)}(\mathbb{Z}_{\ge 0})$. Since $\pi(0) = 0$ and $\pi(u\tilde{b}_i) \ge 1$ for $1 \le u < b_i$, the $s$-th factor in~\eqref{eq:d_dim_axis_gf} has the form $1 + \sum_{u=1}^{b_i - 1} x^{\pi(u\tilde{b}_i) B^s}$ with all nonconstant exponents at least $B^s \to \infty$; hence the infinite product converges in $\mathbb{Z}[[x]]$, and for $|x| < 1$ we have $\sum_{s=0}^{\infty} \sum_{u=1}^{b_i - 1} |x|^{\pi(u\tilde{b}_i) B^s} \le (b_i - 1) \sum_{s=0}^{\infty} |x|^{B^s} < \infty$, giving absolute convergence on $|x| < 1$. By uniqueness of base-$b_i$ expansion and~\eqref{eq:d_dim_axis_seq}, expanding~\eqref{eq:d_dim_axis_gf} reproduces $\sum_{n=0}^{\infty} x^{\mathcal{M}^{(i)}(n)}$ term by term. Separating the $s = 0$ factor in~\eqref{eq:d_dim_axis_gf} yields~\eqref{eq:d_dim_axis_mahler}.
\end{proof}

\subsection{Additive Separability}
\label{subsec:additive_separability}

The classical two-dimensional Z-order space-filling curve provides a well-known additive decomposition in which every nonnegative integer is uniquely represented as $x + 2y$ with $x$ and $y$ drawn from the Moser--de Bruijn sequence. We generalize this property to arbitrary dimension $D \ge 2$ and mixed radices by characterizing when $T(\mathbf{n})$ splits into a sum of its axial projections.

\begin{definition}[\(D\)-Additive Separability]
	\label{def:additive_separability}
	A permutation \(\pi\) of \(\mathbb{Z}_B\) (and the corresponding generator \(G\)) is \emph{\(D\)-additively separable} if \(\pi(0) = 0\) and
	\begin{equation}
		\label{eq:d_dim_additive_separability}
		\pi\bigl(\mathcal{L}(\mathbf{u})\bigr) = \sum_{i=1}^D \pi\bigl(\mathcal{L}(u_i \mathbf{e}_i)\bigr)
		\qquad \text{for all } \mathbf{u} \in \prod_{i=1}^D \mathbb{Z}_{b_i}.
	\end{equation}
\end{definition}

\begin{theorem}[\(D\)-Dimensional Additivity Property]
	\label{thm:global_additivity}
	The mapping $T(\mathbf{n})$ satisfies the global additive identity
	\begin{equation*}
		T(\mathbf{n}) = \sum_{i=1}^D \mathcal{M}^{(i)}(n_i)
	\end{equation*}
	for all $\mathbf{n} \in \mathbb{Z}_{\ge 0}^D$ if and only if the generating permutation $\pi$ is $D$-additively separable. Consequently, when $\pi$ is $D$-additively separable, every $N \in \mathbb{Z}_{\ge 0}$ admits a unique additive representation
	\[
	N = \sum_{i=1}^D \mathcal{M}^{(i)}(n_i), \qquad (n_1, \dots, n_D) \in \mathbb{Z}_{\ge 0}^D.
	\]
\end{theorem}

\begin{proof}
	($\implies$) Evaluating $T(\mathbf{n}) = \sum_{i=1}^D \mathcal{M}^{(i)}(n_i)$ at any single-digit vector $\mathbf{n} = \mathbf{u} \in \prod_{i=1}^D \mathbb{Z}_{b_i}$ (for which $\mathbf{u}_0 = \mathbf{u}$ and $\mathbf{u}_s = \mathbf{0}$ for $s \ge 1$) and using $\pi(0) = 0$ yields~\eqref{eq:d_dim_additive_separability}.
	
	($\impliedby$) Conversely, suppose~\eqref{eq:d_dim_additive_separability} holds. For any $\mathbf{n} \in \mathbb{Z}_{\ge 0}^D$, choose $r \ge 1$ such that $\mathbf{n} \in \prod_{i=1}^D \mathbb{Z}_{b_i^r}$. Substituting~\eqref{eq:d_dim_additive_separability} into~\eqref{eq:d_dim_base_reconstruction} and interchanging the sums over $s$ and $i$ gives
	\[
	T(\mathbf{n})
	= \sum_{s=0}^{r-1} \left( \sum_{i=1}^D \pi\bigl(\mathcal{L}(u_{s,i} \mathbf{e}_i)\bigr) \right) B^s
	= \sum_{i=1}^D \sum_{s=0}^{r-1} \pi\bigl(\mathcal{L}(u_{s,i} \mathbf{e}_i)\bigr) B^s
	= \sum_{i=1}^D \mathcal{M}^{(i)}(n_i).
	\]
	Uniqueness of the representation $N = \sum_{i=1}^D \mathcal{M}^{(i)}(n_i)$ follows from the bijectivity of $T\colon \mathbb{Z}_{\ge 0}^D \to \mathbb{Z}_{\ge 0}$ (Propositions~\ref{prop:bijectivity_d_dim} and~\ref{prop:extension_stability}).
\end{proof}

Global additivity is also characterized by the two-dimensional rectangle condition across all coordinate planes.

\begin{proposition}[Planar Additivity Criterion]
	\label{prop:planar_additivity}
	A permutation $\pi$ with $\pi(0) = 0$ is $D$-additively separable if and only if, for every pair of distinct axes $i, j \in \{1, \dots, D\}$ and every $\mathbf{n} \in \mathbb{Z}_{\ge 0}^D$, the induced mapping $T$ satisfies
	\[
	T(\mathbf{n}) + T(\mathbf{n} + \mathbf{e}_i + \mathbf{e}_j) = T(\mathbf{n} + \mathbf{e}_i) + T(\mathbf{n} + \mathbf{e}_j).
	\]
\end{proposition}

\begin{proof}
	If $\pi$ is $D$-additively separable, Theorem~\ref{thm:global_additivity} gives $T(\mathbf{n}) = \sum_{t=1}^D \mathcal{M}^{(t)}(n_t)$, and the relation holds by cancellation of the axial terms. Conversely, if the planar relation holds, then for any $i \neq j$, any $\mathbf{n} \in \mathbb{Z}_{\ge 0}^D$, and any integers $a_i, a_j \ge 0$, summing the unit-square identity over the $a_i \times a_j$ grid of unit squares in the $(i,j)$-plane yields the telescoping rectangle identity
	\[
	T(\mathbf{n} + a_i\mathbf{e}_i + a_j\mathbf{e}_j) - T(\mathbf{n} + a_i\mathbf{e}_i)
	= T(\mathbf{n} + a_j\mathbf{e}_j) - T(\mathbf{n}).
	\]
	Given $\mathbf{u} = (u_1, \dots, u_D) \in \prod_{t=1}^D \mathbb{Z}_{b_t}$ and $k \in \{2, \dots, D\}$, applying this identity successively for $m = k-1, k-2, \dots, 1$ with $\mathbf{n} = \sum_{t=1}^{m-1} u_t \mathbf{e}_t$, $(i,j) = (m,k)$, and $(a_m, a_k) = (u_m, u_k)$ gives
	\[
	T\Bigl(\sum_{t=1}^{k} u_t \mathbf{e}_t\Bigr) - T\Bigl(\sum_{t=1}^{k-1} u_t \mathbf{e}_t\Bigr)
	= T(u_k \mathbf{e}_k) - T(\mathbf{0})
	= T(u_k \mathbf{e}_k),
	\]
	since $T(\mathbf{0}) = \pi(0) = 0$. Summing over $k = 2, \dots, D$ and adding $T(u_1\mathbf{e}_1)$ yields $T(\mathbf{u}) = \sum_{k=1}^D T(u_k \mathbf{e}_k)$, which is~\eqref{eq:d_dim_additive_separability}.
\end{proof}

\section{The Subclass of Orthotopic Shuffles}
\label{sec:orthotopic_shuffles}

Throughout this section, $G$ denotes a $D$-dimensional generator defined by a permutation $\pi$ of $\mathbb{Z}_B$ satisfying $\pi(0) = 0$.

\begin{definition}[Orthotopic Shuffle]
	\label{def:orthotopic_shuffle}
	A permutation \(\pi\) of \(\mathbb{Z}_B\) (and the corresponding generator \(G\)) is an \emph{orthotopic shuffle} if there exist component permutations \(\sigma^{(i)}\) of \(\mathbb{Z}_{b_i}\) with \(\sigma^{(i)}(0) = 0\) for \(1 \le i \le D\) such that, for every local coordinate vector \(\mathbf{u} = (u_1, \dots, u_D) \in \prod_{i=1}^D \mathbb{Z}_{b_i}\),
	\begin{equation}
		\label{eq:orthotopic_shuffle}
		\pi\bigl(\mathcal{L}(\mathbf{u})\bigr) = \sum_{i=1}^D \sigma^{(i)}(u_i) \tilde{b}_i.
	\end{equation}
\end{definition}

Since $\sigma^{(i)}(0) = 0$ for all $i$, setting $\mathbf{u} = u_i \mathbf{e}_i$ in~\eqref{eq:orthotopic_shuffle} gives $\pi\bigl(\mathcal{L}(u_i\mathbf{e}_i)\bigr) = \sigma^{(i)}(u_i)\tilde{b}_i$. Summing over $i$ and comparing with~\eqref{eq:orthotopic_shuffle} yields $\pi\bigl(\mathcal{L}(\mathbf{u})\bigr) = \sum_{i=1}^D \pi\bigl(\mathcal{L}(u_i\mathbf{e}_i)\bigr)$, so every orthotopic shuffle is $D$-additively separable. By Theorem~\ref{thm:global_additivity} and~\eqref{eq:d_dim_axis_seq}, an orthotopic shuffle therefore satisfies $T(\mathbf{n}) = \sum_{i=1}^D \mathcal{M}^{(i)}(n_i)$ with
\[
\mathcal{M}^{(i)}(n_i) = \tilde{b}_i \sum_{s \ge 0} \sigma^{(i)}(u_{s,i})\, B^s ,
\]
so each axis sequence is determined by the component permutation $\sigma^{(i)}$. The identity permutation is the trivial orthotopic shuffle ($\sigma^{(i)} = \mathrm{id}$ for all $i$).

\begin{theorem}[Generalized Scaling Symmetry]
	\label{thm:D_scaling_symmetry}
	Let $\pi$ be a $D$-additively separable permutation of $\mathbb{Z}_B$, and for each axis $i$ let $\mathcal{Y}_i = \{ \pi(\mathcal{L}(u_i\mathbf{e}_i)) : u_i \in \mathbb{Z}_{b_i} \}$ denote the entry set of $G$ along the $i$-th coordinate axis. If
	\begin{equation}
		\label{eq:D_scaling_condition}
		\mathcal{Y}_i = \{0, \tilde{b}_i, 2\tilde{b}_i, \dots, (b_i-1)\tilde{b}_i\}
	\end{equation}
	holds for $D-1$ of the coordinate axes, then it holds for the remaining axis as well.
\end{theorem}

\begin{proof}
	Additive separability and bijectivity of $\pi$ give $\{0,\dots,B-1\} = \mathcal{Y}_1 \oplus \cdots \oplus \mathcal{Y}_D$. Let $j$ be the remaining axis and put $P = \tilde{b}_j$, $Q = b_jP$. The sum $S$ of the other $D-1$ sets consists of the integers in $\mathbb{Z}_B$ whose $j$-th mixed-radix digit is $0$, so $S \cap [0,Q) = \mathbb{Z}_P$. We show by induction on $k$ that $kP \in \mathcal{Y}_j$ for $0 \le k < b_j$; since $|\mathcal{Y}_j| = b_j$, this proves the claim. The case $k=0$ is $\pi(0)=0$. For $1 \le k < b_j$, write $kP = s + y$ with $s \in S$, $y \in \mathcal{Y}_j$. As $s \le kP < Q$, we have $s \in \mathbb{Z}_P$, hence $y \in ((k-1)P, kP]$. If $y < kP$, then $y = (k-1)P + c$ with $0 < c < P$, which gives $y$ two representations, $y = 0 + y$ and $y = c + (k-1)P$, a contradiction (here $c \in \mathbb{Z}_P \subseteq S$, and $(k-1)P \in \mathcal{Y}_j$ by the induction hypothesis). Hence $y = kP$.
\end{proof}

\noindent When~\eqref{eq:D_scaling_condition} holds for all $i$, we say that $\pi$ satisfies the \emph{generalized scaling symmetry condition}.

\begin{proposition}[Equivalence of Scaling Symmetry and Orthotopic Shuffles]
	\label{prop:D_equivalence_shuffle}
	Let $\pi$ be a $D$-additively separable permutation of $\mathbb{Z}_B$. Then $\pi$ satisfies the generalized scaling symmetry condition if and only if $\pi$ is an orthotopic shuffle.
\end{proposition}

\begin{proof}
	If $\pi$ is an orthotopic shuffle, then $\mathcal{Y}_i = \{\sigma^{(i)}(u)\tilde{b}_i : u \in \mathbb{Z}_{b_i}\}$, which is~\eqref{eq:D_scaling_condition} because $\sigma^{(i)}$ is a permutation. Conversely, if~\eqref{eq:D_scaling_condition} holds for all $i$, then $\sigma^{(i)}(u) = \pi(\mathcal{L}(u\mathbf{e}_i))/\tilde{b}_i$ defines a permutation of $\mathbb{Z}_{b_i}$ with $\sigma^{(i)}(0)=0$, and additive separability gives~\eqref{eq:orthotopic_shuffle}.
\end{proof}

\begin{proposition}[Orthogonal Decomposition of Orthotopic Shuffles]
	\label{prop:D_orthogonal_decomposition_shuffles}
	Let $\pi$ be an orthotopic shuffle and $r \ge 1$. For each axis $i$, the component array
	\[
	L_i(\mathbf{n}) = \left\lfloor \frac{T_r[G](\mathbf{n})}{\tilde{b}_i} \right\rfloor \bmod b_i
	\]
	satisfies $L_i(\mathbf{n}) = \sigma^{(i)}(u_{0,i})$, where $u_{0,i} = n_i \bmod b_i$. Hence, on every sub-block of dimensions $b_1 \times \cdots \times b_D$, $L_i$ takes each value of $\mathbb{Z}_{b_i}$ exactly once along every line parallel to the $i$-th axis and is constant along the other axes, and $\mathbf{n} \mapsto ( L_1(\mathbf{n}), \dots, L_D(\mathbf{n}) )$ is a bijection from the sub-block onto $\prod_{i=1}^D \mathbb{Z}_{b_i}$.
\end{proposition}

\begin{proof}
	Write $T_r[G](\mathbf{n}) = G_{\mathbf{u}_0} + BK$ with $K \in \mathbb{Z}$. Since $\tilde{b}_i \mid B$ and $b_i \mid B/\tilde{b}_i$, the quantity $L_i(\mathbf{n})$ is the $i$-th mixed-radix digit of $G_{\mathbf{u}_0}$, which is $\sigma^{(i)}(u_{0,i})$ by~\eqref{eq:orthotopic_shuffle}.
\end{proof}

\section{Enumeration and Hierarchy of \(D\)-Additively Separable Permutations}
\label{sec:enumeration_d_dim}

\subsection{Tiling Tuples and Smirnov-Word Enumeration}
\label{subsec:tiling_enumeration}

Throughout, \(D\ge2\), \(\mathbf b=(b_1,\dots,b_D)\) with \(b_i\ge2\),
and \(B=\prod_{i=1}^{D}b_i\). A \(D\)-additively separable permutation \(\pi\) of
\(\mathbb Z_B\) is determined by its axis values
\(\pi(\mathcal L(u\,\mathbf e_i))\), \(0\le u<b_i\), \(1\le i\le D\).

\begin{definition}[Tiling Tuple]
	\label{def:tiling_tuple}
	A tuple \((\mathcal V_1,\dots,\mathcal V_D)\) of finite subsets of
	\(\mathbb Z_{\ge0}\) is called a \emph{\(\mathbf b\)-tiling tuple} if
	\(|\mathcal V_i|=b_i\) for \(1\le i\le D\) and
	\(\mathcal V_1\oplus\cdots\oplus\mathcal V_D=\{0,1,\dots,B-1\}\).
\end{definition}

\noindent Since \(\mathcal V_1,\dots,\mathcal V_D \subseteq \mathbb Z_{\ge0}\), the unique representation
\(0=v_1+\cdots+v_D\) forces \(0\in\mathcal V_i\) for every~\(i\).
Consequently, an element \(x\in\mathcal V_i\cap\mathcal V_k\) with
\(i\ne k\) has the two representations with \(x\) in position \(i\) or
in position \(k\) and \(0\) elsewhere, so \(x=0\); hence
\(\mathcal V_i\cap\mathcal V_k=\{0\}\) for all \(i\ne k\).

\noindent A \emph{listing} of a finite set \(S\) is a sequence in which each element of \(S\) appears exactly once.

\begin{lemma}[Axis--Tiling Correspondence in Dimension \(D\)]
	\label{lem:axis_tiling_D}
	The map \(\pi\longmapsto \Bigl( \bigl(\pi(\mathcal L(u\,\mathbf e_i))\bigr)_{0\le u<b_i} \Bigr)_{1\le i\le D}\) is a bijection from the set of \(D\)-additively separable permutations of \(\mathbb Z_B\) onto the set of \(D\)-tuples of listings \(\bigl(v^{(i)}_0,\dots,v^{(i)}_{b_i-1}\bigr)\) (\(1\le i\le D\)) of \(\mathcal V_1,\dots,\mathcal V_D\), respectively, for some \(\mathbf b\)-tiling tuple \((\mathcal V_1,\dots,\mathcal V_D)\), with \(v^{(i)}_0=0\) (\(1\le i\le D\)). The inverse map is given by \(\pi(\mathcal L(\mathbf u)) = \sum_{i=1}^{D}v^{(i)}_{u_i}\) for \(\mathbf u\in\prod_{i=1}^{D}\mathbb Z_{b_i}\).
\end{lemma}

\begin{proof}
	\emph{Step 1. From permutations to tiling data.}
	Let \(\pi\) be \(D\)-additively separable, and set \(v^{(i)}_u = \pi(\mathcal L(u\,\mathbf e_i))\) and \(\mathcal V_i = \{v^{(i)}_u : 0 \le u < b_i\}\) for \(1 \le i \le D\). Since \(\pi\) and \(\mathcal L\) are injective, each \(\bigl(v^{(i)}_u\bigr)_{0 \le u < b_i}\) is a listing of \(\mathcal V_i\), so \(|\mathcal V_i| = b_i\); moreover \(v^{(i)}_0 = \pi(0) = 0\).
	
	Given \(N \in \mathbb Z_B\), surjectivity of \(\pi\) and \(\mathcal L\) gives \(N = \pi(\mathcal L(\mathbf u))\) for some \(\mathbf u = (u_1, \dots, u_D) \in \prod_{i=1}^D \mathbb Z_{b_i}\), and \(D\)-additive separability~\eqref{eq:d_dim_additive_separability} yields \(N = \sum_{i=1}^D \pi(\mathcal L(u_i\,\mathbf e_i)) = \sum_{i=1}^D v^{(i)}_{u_i}\). If \(\sum_{i=1}^D v^{(i)}_{u_i} = \sum_{i=1}^D v^{(i)}_{u'_i}\), then \(\pi(\mathcal L(\mathbf u)) = \pi(\mathcal L(\mathbf u'))\), so \(\mathbf u = \mathbf u'\) by injectivity of \(\pi\) and \(\mathcal L\). Hence \((v_1, \dots, v_D) \mapsto v_1 + \cdots + v_D\) is a bijection from \(\mathcal V_1 \times \cdots \times \mathcal V_D\) onto \(\mathbb Z_B\), and \((\mathcal V_1, \dots, \mathcal V_D)\) is a \(\mathbf b\)-tiling tuple.
	
	\emph{Step 2. From tiling data to permutations.}
	Let \(\bigl(v^{(i)}_0, \dots, v^{(i)}_{b_i-1}\bigr)\) (\(1 \le i \le D\)) be listings of \(\mathcal V_1, \dots, \mathcal V_D\) for a \(\mathbf b\)-tiling tuple \((\mathcal V_1, \dots, \mathcal V_D)\), with \(v^{(i)}_0 = 0\). The inverse mixed-radix bijection \(\mathcal L^{-1}\colon \mathbb Z_B \to \prod_{i=1}^D \mathbb Z_{b_i}\), the bijection \(\mathbf u \mapsto (v^{(1)}_{u_1}, \dots, v^{(D)}_{u_D})\) onto \(\mathcal V_1 \times \cdots \times \mathcal V_D\) (since each \(\bigl(v^{(i)}_u\bigr)\) is a listing), and the tiling bijection \((v_1, \dots, v_D) \mapsto \sum_{i=1}^D v_i\) onto \(\mathbb Z_B\) compose to a permutation \(\pi\) of \(\mathbb Z_B\) satisfying \(\pi(\mathcal L(\mathbf u)) = \sum_{i=1}^D v^{(i)}_{u_i}\). Since \(v^{(i)}_0 = 0\) for all \(i\), we have \(\pi(\mathcal L(u\,\mathbf e_i)) = v^{(i)}_u\) and \(\pi(0) = 0\); hence \(\pi(\mathcal L(\mathbf u)) = \sum_{i=1}^D \pi(\mathcal L(u_i\,\mathbf e_i))\), so \(\pi\) is \(D\)-additively separable.
	
	\emph{Step 3. The two maps are mutually inverse.}
	The identities \(\pi(\mathcal L(u\,\mathbf e_i)) = v^{(i)}_u\) show that applying the inverse and then the forward map returns \(\bigl((v^{(i)}_u)_{0 \le u < b_i}\bigr)_{1 \le i \le D}\). Conversely, starting from \(\pi\), the reconstructed permutation satisfies \(\pi'(\mathcal L(\mathbf u)) = \sum_{i=1}^D \pi(\mathcal L(u_i\,\mathbf e_i)) = \pi(\mathcal L(\mathbf u))\), so \(\pi' = \pi\).
\end{proof}

\begin{corollary}[Reduction to Tiling Tuples]
	\label{cor:reduction}
	Let \(q(\mathbf b)\) denote the number of \(\mathbf b\)-tiling tuples.
	Then the number of \(D\)-additively separable
	permutations of \(\mathbb Z_B\) is \(q(\mathbf b)\prod_{i=1}^{D}(b_i-1)!.\)
\end{corollary}

\begin{proof}
	By Lemma~\ref{lem:axis_tiling_D}, the set of \(D\)-additively separable permutations of \(\mathbb Z_B\) is partitioned according to their associated \(\mathbf b\)-tiling tuples, and each of the \(q(\mathbf b)\) classes admits exactly \(\prod_{i=1}^D (b_i - 1)!\) tuples of listings with \(0\) in each initial position.
\end{proof}

\begin{definition}[Canonical Tiling Tuple]
	\label{def:canonical}
	Let \(d_1,\dots,d_L\ge2\) with \(\prod_{t=1}^{L}d_t=B\), and let
	\(\alpha\colon\{1,\dots,L\}\to\{1,\dots,D\}\) satisfy
	\(\alpha(t)\ne\alpha(t+1)\) for \(1\le t<L\) and
	\(\prod_{t\in\mathcal I_i}d_t=b_i\) for \(1\le i\le D\), where
	\(\mathcal I_i=\{t:\alpha(t)=i\}\). We call
	\((d_1,\dots,d_L;\alpha)\) a \emph{joint ordered factorization} of
	\(\mathbf b\). With \(Q_t=\prod_{s<t}d_s\) (so \(Q_1=1\)), the
	\emph{canonical tiling tuple} associated with these data is
	\[
	\mathcal V_i=\Bigl\{\sum_{t\in\mathcal I_i}a_tQ_t:
	0\le a_t<d_t\Bigr\},
	\qquad 1\le i\le D.
	\]
\end{definition}

\begin{theorem}[Factorization of Tiling Tuples]
	\label{thm:hls_sum_system_factorization}
	The construction of a canonical tiling tuple is a
	bijection from the set of joint ordered factorizations of \(\mathbf b\)
	onto the set of \(\mathbf b\)-tiling tuples.
\end{theorem}

\begin{proof}
	By~\cite[Theorem~6.7]{HuxleyLettingtonSchmidt2019}, every canonical
	tiling tuple is a \(\mathbf b\)-tiling tuple and every \(\mathbf b\)-tiling
	tuple arises in this way. It remains to show that the tuple
	\((\mathcal V_1,\dots,\mathcal V_D)\) uniquely determines the data, which we
	prove by induction on \(B\) (over all dimensions \(D\ge2\) and side
	lengths \(b_i\ge2\)). Since \(b_i\ge2\) for all \(i\), every
	\(\mathcal I_i\) is non-empty and \(L\ge D\ge2\). Because
	\(1\in\mathcal V_1\oplus\cdots\oplus\mathcal V_D\) and
	\(\mathcal V_i\cap\mathcal V_k=\{0\}\) for \(i\ne k\), the element \(1\)
	belongs to a unique component \(\mathcal V_j\), which identifies
	\(\alpha(1)=j\). For \(i\ne j\) we have \(1\notin\mathcal I_i\), so every
	element of \(\mathcal V_i\) is a multiple of \(Q_2=d_1\); and since
	\(\alpha(2)\ne j\), the element \(d_1=Q_2\) lies in
	\(\mathcal V_{\alpha(2)}\), one of these sets. Hence
	\[
	d_1 = \min_{i\ne j}\min(\mathcal V_i\setminus\{0\}),
	\]
	and \(\mathcal V_j\cap[0,d_1)=\{0,\dots,d_1-1\}\).
	
	Moreover, \(\mathcal V_j=\{0,\dots,d_1-1\}\oplus d_1\mathcal V_j'\) and
	\(\mathcal V_i=d_1\mathcal V_i'\) for \(i\ne j\), where
	\(\mathcal V_j'=\{x/d_1:x\in\mathcal V_j,\ d_1\mid x\}\) and
	\(\mathcal V_i'=\{x/d_1:x\in\mathcal V_i\}\) (\(i\ne j\)) are determined
	by \((\mathcal V_1,\dots,\mathcal V_D)\). If \(\mathcal V_j'\ne\{0\}\),
	then \(b_j/d_1\ge2\) and \((\mathcal V_1',\dots,\mathcal V_D')\) is the
	canonical tiling tuple of \((d_2,\dots,d_L)\) with the shifted index map
	\(t\mapsto\alpha(t+1)\) for \((b_1,\dots,b_j/d_1,\dots,b_D)\). If
	\(\mathcal V_j'=\{0\}\), then \(j\notin\{\alpha(2),\dots,\alpha(L)\}\);
	for \(D=2\) the single remaining set is \(\{0,\dots,d_2-1\}\) with
	\(L=2\) and \(d_2=b_i\), where \(i\) is the index other than \(j\), while
	for \(D\ge3\) the \((D-1)\)-tuple \((\mathcal V_i')_{i\ne j}\) is the
	canonical tiling tuple of \((d_2,\dots,d_L)\) for \((b_i)_{i\ne j}\) (with
	the labels \(i\ne j\) renumbered). In the remaining cases, the data are
	uniquely recovered by the induction hypothesis, since \(B/d_1<B\).
\end{proof}

The number \(q(\mathbf b)\) was computed by Lettington and
Schmidt~\cite[Theorem~4]{LettingtonSchmidt2020} in terms of associated
divisor functions. We express it through ordered factorizations and Smirnov
words, which separates the factorization of each \(b_i\) from the
interleaving of the factor blocks.

\begin{definition}[Ordered Factorizations]
	\label{def:ordered_factorizations}
	Let \(\beta_k(n)\) denote the number of ordered factorizations of \(n\) into exactly \(k\) factors greater than or equal to \(2\):
	\[
	\beta_k(n) = \left| \left\{ (d_1,\dots,d_k)\in(\mathbb Z_{\ge2})^k: \prod_{j=1}^{k}d_j=n \right\} \right|.
	\]
\end{definition}

A \emph{Smirnov word} is a word in which no two adjacent letters are equal.

\begin{lemma}[Smirnov Interleaving]
	\label{lem:smirnov_interleaving}
	For \(\mathbf k=(k_1,\dots,k_D)\in\mathbb Z_{>0}^{D}\), the number
	\(\mathcal N(\mathbf k)\) of Smirnov words over \(\{1,\dots,D\}\) with exactly
	\(k_i\) occurrences of~\(i\) is
	\[
	\mathcal N(\mathbf k)
	=[x_1^{k_1}\cdots x_D^{k_D}]
	\Bigl(1-\sum_{i=1}^{D}\frac{x_i}{1+x_i}\Bigr)^{-1}.
	\]
\end{lemma}

\begin{proof}
	This is the multivariate generating function for Smirnov
	words; see Flajolet and Sedgewick~\cite[Example~III.24]{Flajolet2009}.
\end{proof}

Expanding the outer geometric series,
\[
\Bigl(1-\sum_{i=1}^{D}\frac{x_i}{1+x_i}\Bigr)^{-1}
=\sum_{\mathbf j\in\mathbb Z_{\ge0}^{D}}\binom{|\mathbf j|}{\mathbf j}
\prod_{i=1}^{D}\Bigl(\frac{x_i}{1+x_i}\Bigr)^{j_i},
\]
and using \([x^k]\bigl(x/(1+x)\bigr)^{j}=(-1)^{k-j}\binom{k-1}{k-j}\) for
\(1\le j\le k\) with the substitution \(s_i=k_i-j_i\) gives the explicit
formula
\[
\mathcal N(\mathbf k)
=\sum_{\mathbf 0\le\mathbf s\le\mathbf k-\mathbf 1}
(-1)^{|\mathbf s|}
\binom{\mathbf k-\mathbf 1}{\mathbf s}
\binom{|\mathbf k-\mathbf s|}{\mathbf k-\mathbf s},
\]
with componentwise inequalities, \(|\mathbf s|=\sum_i s_i\),
\(\binom{\mathbf k-\mathbf 1}{\mathbf s}=\prod_i\binom{k_i-1}{s_i}\),
and multinomial coefficient
\(\binom{|\mathbf k-\mathbf s|}{\mathbf k-\mathbf s}\); these are the non-adjacency coefficients of Lettington and
Schmidt~\cite[Theorem~3]{LettingtonSchmidt2020}.

\begin{theorem}[Smirnov-Word Formula for \(q(\mathbf b)\)]
	\label{thm:enumeration_d_dim_canonical}
	With \(\beta_k(n)\) denoting the number of ordered factorizations of \(n\) into \(k\) factors greater than or equal to~\(2\),
	\begin{equation}
		\label{eq:q_b_formula}
		q(\mathbf b)
		=\sum_{\mathbf k\in\mathbb Z_{>0}^{D}}
		\mathcal N(\mathbf k)\prod_{i=1}^{D}\beta_{k_i}(b_i).
	\end{equation}
\end{theorem}

\begin{proof}
	The sum is finite: an ordered factorization of \(b_i\) into \(k_i\)
	factors greater than or equal to~\(2\) requires \(2^{k_i}\le b_i\), so
	\[
	\beta_{k_i}(b_i)=0
	\qquad\text{whenever}\qquad
	k_i>\lfloor\log_2 b_i\rfloor.
	\]
	
	By Theorem~\ref{thm:hls_sum_system_factorization}, \(q(\mathbf b)\) is
	the number of joint ordered factorizations of \(\mathbf b\). Such a
	factorization consists of ordered factorizations of \(b_1,\dots,b_D\)
	into \(k_1,\dots,k_D\ge1\) factors, counted by
	\(\prod_i\beta_{k_i}(b_i)\), together with an interleaving in which
	consecutive factors belong to different components, counted by
	\(\mathcal N(\mathbf k)\) by Lemma~\ref{lem:smirnov_interleaving}.
	Summing over \(\mathbf k\) gives~\eqref{eq:q_b_formula}.
\end{proof}

\noindent Combined with Corollary~\ref{cor:reduction},~\eqref{eq:q_b_formula} gives the number of \(D\)-additively separable permutations explicitly.

\begin{corollary}[Prime-Dimension Bound]
	\label{cor:prime_dimension_bound}
	\(q(\mathbf b)\ge D!\), with equality if and only if every \(b_i\) is
	prime.
\end{corollary}

\begin{proof}
	This is Lettington and Schmidt~\cite[Theorem~5]{LettingtonSchmidt2020}. It also follows
	from~\eqref{eq:q_b_formula}: all terms are nonnegative, the term \(\mathbf k=(1,\dots,1)\) contributes \(\mathcal N(1,\dots,1)=D!\), and it is the only nonzero term exactly when every \(b_i\) is prime.
	If some \(b_i\) is composite, then \(\beta_2(b_i)>0\). Consider the term with \(k_i=2\) and \(k_j=1\) for \(j\ne i\). Since \(\beta_1(b_j)=1\) for every \(j\ne i\), this term is \(\mathcal N(\mathbf k)\,\beta_2(b_i)\). Moreover, \(\mathcal N(\mathbf k)>0\): since \(D\ge2\), choose \(j\ne i\). Then the word \(iji\) followed by the remaining \(D-2\) letters in any order has the required multiplicities and no two adjacent letters equal. Hence the term is positive, and therefore \(q(\mathbf b)>D!\).
\end{proof}

\begin{remark}[Dependence on Prime Signatures]
	\label{rem:prime_signature}
	The enumeration \(q(\mathbf b)\) depends on each dimension \(b_i\) only through its ordered-factorization sequence \(\bigl(\beta_k(b_i)\bigr)_{k\ge1}\), and hence only through its prime signature (the multiset of exponents in its prime factorization). Consequently, integers with the same prime signature---such as \(6=2\cdot3\) and \(10=2\cdot5\), or \(4=2^2\) and \(9=3^2\)---are interchangeable in \(q(\mathbf b)\), and any two prime dimensions yield the same value.
\end{remark}

In dimension $D = 2$ with $(b_1, b_2) = (h, w)$, the bivariate Smirnov generating function simplifies to
\[
\left(1 - \frac{x}{1+x} - \frac{y}{1+y}\right)^{-1} = \frac{(1+x)(1+y)}{1 - xy},
\]
whose coefficient $[x^{k_1}y^{k_2}]$ for $k_1, k_2 \ge 1$ equals $2$ if $k_1 = k_2$, $1$ if $|k_1 - k_2| = 1$, and $0$ otherwise. Equation~\eqref{eq:q_b_formula} therefore specializes to
\begin{equation}
	\label{eq:q_hw_formula}
	q(h,w) = 2\sum_{k\ge1}\beta_k(w)\,\beta_k(h) + \sum_{k\ge1}\beta_{k+1}(w)\,\beta_k(h) + \sum_{k\ge1}\beta_k(w)\,\beta_{k+1}(h).
\end{equation}
In the square case $h = w = b \ge 2$, this becomes $q(b,b) = 2\sum_{k\ge1}\beta_k(b)\bigl(\beta_k(b) + \beta_{k+1}(b)\bigr)$. The OEIS sequence~\seqnum{A273013} counts arrangements of nonnegative integers on a pair of $b$-sided dice whose pairwise sums cover $\{0, 1, \dots, b^2 - 1\}$, i.e., $(b,b)$-tiling pairs with unlabeled components; since $\mathcal{V}_1 \cap \mathcal{V}_2 = \{0\}$ and $b \ge 2$, the swap $(\mathcal{V}_1, \mathcal{V}_2) \mapsto (\mathcal{V}_2, \mathcal{V}_1)$ has no fixed points, giving $q(b,b) = 2\,a(b)$ for $b \ge 2$, where $a(b)$ is the $b$-th term of~\seqnum{A273013}.

Tables~\ref{tab:q_hw_values} and~\ref{tab:q_2_b2_b3} illustrate~\eqref{eq:q_hw_formula} and~\eqref{eq:q_b_formula} in dimensions $D = 2$ and $D = 3$. By symmetry in the arguments, both arrays are shown in lower-triangular form; by Remark~\ref{rem:prime_signature}, Table~\ref{tab:q_2_b2_b3} also gives $q(p, b_2, b_3)$ for every prime $p$.

\begin{table}[ht]
	\centering
	\begin{tabular}{lccccccccccc}
		\toprule
		& \multicolumn{11}{c}{$w$} \\
		\cmidrule(lr){2-12}
		$h$ & 2 & 3 & 4 & 5 & 6 & 7 & 8 & 9 & 10 & 11 & 12 \\
		\midrule
		2  & 2 &   &   &   &    &   &    &    &    &   &    \\
		3  & 2 & 2 &   &   &    &   &    &    &    &   &    \\
		4  & 3 & 3 & 6 &   &    &   &    &    &    &   &    \\
		5  & 2 & 2 & 3 & 2 &    &   &    &    &    &   &    \\
		6  & 4 & 4 & 9 & 4 & 14 &   &    &    &    &   &    \\
		7  & 2 & 2 & 3 & 2 & 4  & 2 &    &    &    &   &    \\
		8  & 4 & 4 & 10& 4 & 16 & 4 & 20 &    &    &   &    \\
		9  & 3 & 3 & 6 & 3 & 9  & 3 & 10 & 6  &    &   &    \\
		10 & 4 & 4 & 9 & 4 & 14 & 4 & 16 & 9  & 14 &   &    \\
		11 & 2 & 2 & 3 & 2 & 4  & 2 & 4  & 3  & 4  & 2 &    \\
		12 & 6 & 6 & 18& 6 & 30 & 6 & 40 & 18 & 30 & 6 & 84 \\
		\bottomrule
	\end{tabular}
	\caption{Number of $(h,w)$-tiling pairs $q(h,w)$ for $2 \le w \le h \le 12$, computed from~\eqref{eq:q_hw_formula}.}
	\label{tab:q_hw_values}
\end{table}

\begin{table}[ht]
	\centering
	\begin{tabular}{lccccccccccc}
		\toprule
		& \multicolumn{11}{c}{$b_3$} \\
		\cmidrule(lr){2-12}
		$b_2$ & 2 & 3 & 4 & 5 & 6 & 7 & 8 & 9 & 10 & 11 & 12 \\
		\midrule
		2  & 6  &    &     &    &     &    &     &    &     &    &     \\
		3  & 6  & 6  &     &    &     &    &     &    &     &    &     \\
		4  & 12 & 12 & 30  &    &     &    &     &    &     &    &     \\
		5  & 6  & 6  & 12  & 6  &     &    &     &    &     &    &     \\
		6  & 18 & 18 & 48  & 18 & 78  &    &     &    &     &    &     \\
		7  & 6  & 6  & 12  & 6  & 18  & 6  &     &    &     &    &     \\
		8  & 20 & 20 & 60  & 20 & 100 & 20 & 140 &    &     &    &     \\
		9  & 12 & 12 & 30  & 12 & 48  & 12 & 60  & 30 &     &    &     \\
		10 & 18 & 18 & 48  & 18 & 78  & 18 & 100 & 48 & 78  &    &     \\
		11 & 6  & 6  & 12  & 6  & 18  & 6  & 20  & 12 & 18  & 6  &     \\
		12 & 36 & 36 & 120 & 36 & 204 & 36 & 300 & 120 & 204 & 36 & 660 \\
		\bottomrule
	\end{tabular}
	\caption{Number of $\mathbf{b}$-tiling tuples $q(2,b_2,b_3)$ for $2 \le b_3 \le b_2 \le 12$, computed from~\eqref{eq:q_b_formula}.}
	\label{tab:q_2_b2_b3}
\end{table}

\subsection{Hierarchy of \(D\)-Dimensional Generator Classes}
\label{sec:generator_hierarchy}

For fixed dimensions $\mathbf{b} = (b_1, \dots, b_D)$ with $b_i \ge 2$ and capacity $B = \prod_{i=1}^D b_i$, we categorize $D$-dimensional generators $G$ (via their defining permutations $\pi$ of $\mathbb{Z}_B$) into four nested classes:

\begin{enumerate}
	\item \emph{General Permutations} $\mathcal{S}_1(\mathbf{b})$: The set of all permutations of $\mathbb{Z}_B$,
	\[
	|\mathcal{S}_1(\mathbf{b})| = B!.
	\]
	
	\item \emph{Zero-Fixing (Stable) Permutations} $\mathcal{S}_2(\mathbf{b})$: The set of permutations fixing the origin ($\pi(0) = 0$), which by Proposition~\ref{prop:extension_stability} characterizes extension stability on $\mathbb{Z}_{\ge 0}^D$,
	\[
	|\mathcal{S}_2(\mathbf{b})| = (B - 1)!.
	\]
	
	\item \emph{$D$-Additively Separable Permutations} $\mathcal{S}_3(\mathbf{b})$: The set of permutations in $\mathcal{S}_2(\mathbf{b})$ satisfying the $D$-dimensional separability condition~\eqref{eq:d_dim_additive_separability}, $\pi\bigl(\mathcal{L}(\mathbf{u})\bigr) = \sum_{i=1}^D \pi\bigl(\mathcal{L}(u_i \mathbf{e}_i)\bigr)$,
	\[
	|\mathcal{S}_3(\mathbf{b})| = q(\mathbf{b})\prod_{i=1}^{D}(b_i-1)!.
	\]
	
	\item \emph{Orthotopic Shuffles} $\mathcal{S}_4(\mathbf{b})$: The subclass of $D$-additively separable permutations defined by component-wise reordering~\eqref{eq:orthotopic_shuffle}, $\pi\bigl(\mathcal{L}(\mathbf{u})\bigr) = \sum_{i=1}^D \sigma^{(i)}(u_i)\tilde{b}_i$,
	\[
	|\mathcal{S}_4(\mathbf{b})| = \prod_{i=1}^D (b_i - 1)!.
	\]
\end{enumerate}

For all $b_i \ge 2$, these classes form a strictly nested hierarchy:
\[
\mathcal{S}_4(\mathbf{b}) \subsetneq \mathcal{S}_3(\mathbf{b}) \subsetneq \mathcal{S}_2(\mathbf{b}) \subsetneq \mathcal{S}_1(\mathbf{b}).
\]
Indeed, since $q(\mathbf{b}) \ge D! \ge 2$ by Corollary~\ref{cor:prime_dimension_bound}, the inclusion $\mathcal{S}_4(\mathbf{b}) \subsetneq \mathcal{S}_3(\mathbf{b})$ is always strict, reflecting the presence of at least the $D!$ canonical tiling tuples corresponding to the permutations of the $D$ coordinate axes. Likewise, $\mathcal{S}_3(\mathbf{b}) \subsetneq \mathcal{S}_2(\mathbf{b})$ is always strict because transposing the distinct nonzero values $\tilde{b}_1 = \mathcal{L}(\mathbf{e}_1)$ and $\tilde{b}_1 + \tilde{b}_2 = \mathcal{L}(\mathbf{e}_1 + \mathbf{e}_2)$ in the identity permutation fixes $0$ while violating~\eqref{eq:d_dim_additive_separability} at $\mathbf{u} = \mathbf{e}_1 + \mathbf{e}_2$, and $\mathcal{S}_2(\mathbf{b}) \subsetneq \mathcal{S}_1(\mathbf{b})$ holds since $B \ge 4$.

\section{The Identity Hypercube and Z-Order Indexing}
\label{sec:identity_hypercube}

We consider the special case of a \( D \)-dimensional hypercube generator with side length \( b \ge 2 \), where \( b_1 = \cdots = b_D = b \) and \( B = b^D \). When the underlying permutation is the identity, the recursive mapping \( T_r[G] \) coincides with the standard digit-interleaving map, that is, the \( D \)-dimensional Z-order curve (Morton code)~\cite{Morton1966}.

\begin{definition}[\( D \)-Way Digit Interleaving]
	\label{def:interleaving}
	For any coordinate vector \( \mathbf{n} = (n_1, \dots, n_D) \in \mathbb{Z}_{\ge 0}^D \), let the base-\( b \) expansion of each coordinate be
	\[
	n_i = \sum_{s \ge 0} u_{s,i} b^s, \qquad u_{s,i} \in \mathbb{Z}_b.
	\]
	The \emph{\( D \)-way digit interleaving} of \( \mathbf{n} \), denoted by \( \mathcal{I}(\mathbf{n}) \), is the integer defined by
	\[
	\mathcal{I}(\mathbf{n}) = \sum_{s \ge 0} \left( \sum_{i=1}^D u_{s,i} b^{D-i} \right) B^s = \sum_{s \ge 0} \sum_{i=1}^D u_{s,i} b^{Ds + D - i}.
	\]
\end{definition}

\begin{theorem}[Interleaving Equivalence]
	\label{thm:interleaving_equivalence}
	Let \( G \) be the \( D \)-dimensional hypercube generator of side length \( b \) and capacity \( B=b^D \) defined by a permutation \( \pi \) of \( \mathbb{Z}_B \),
	\[
	G_{\mathbf{u}} = \pi(\mathcal{L}(\mathbf{u})) \qquad \text{for all } \mathbf{u} \in \mathbb{Z}_b^D.
	\]
	For any recursion level \( r \ge 1 \), the recursive mapping \( T_r[G] \colon \mathbb{Z}_{b^r}^D \to \mathbb{Z}_{B^r} \) coincides with the \( D \)-way digit-interleaving map,
	\[
	T_r[G](\mathbf{n}) = \mathcal{I}(\mathbf{n}) \qquad \text{for all } \mathbf{n} \in \mathbb{Z}_{b^r}^D,
	\]
	if and only if the generating permutation is the identity mapping:
	\[
	\pi(j) = j \qquad \text{for all } j \in \mathbb{Z}_B.
	\]
\end{theorem}

\begin{proof}
	Write each coordinate of \( \mathbf{n} = (n_1, \dots, n_D) \in \mathbb{Z}_{b^r}^D \) in base~\( b \),
	\[
	n_i = \sum_{s=0}^{r-1} u_{s,i} b^s, \qquad u_{s,i} \in \mathbb{Z}_b,
	\]
	and set \( \mathbf{u}_s = (u_{s,1}, \dots, u_{s,D}) \in \mathbb{Z}_b^D \). By~\eqref{eq:d_dim_base_reconstruction},
	\[
	T_r[G](\mathbf{n}) = \sum_{s=0}^{r-1} B^s \pi(\mathcal{L}(\mathbf{u}_s)).
	\]
	For \( b_1 = \cdots = b_D = b \), the place values in~\eqref{eq:lex_index} are \( \tilde{b}_i = b^{D-i} \), so \( \mathcal{L}(\mathbf{u}) = \sum_{i=1}^D u_i b^{D-i} \). Hence, we obtain
	\[
	\mathcal{I}(\mathbf{n}) = \sum_{s=0}^{r-1} B^s \mathcal{L}(\mathbf{u}_s).
	\]
	
	\( (\impliedby) \) If \( \pi \) is the identity, the two expansions coincide term by term, so \( T_r[G] = \mathcal{I} \) on \( \mathbb{Z}_{b^r}^D \).
	
	\( (\implies) \) Conversely, assume that \( T_r[G] = \mathcal{I} \) on \( \mathbb{Z}_{b^r}^D \). Since \( \mathcal{L}(\mathbf{0}) = 0 \), taking \( \mathbf{n} = \mathbf{0} \) gives
	\[
	\pi(0)\sum_{s=0}^{r-1} B^s = T_r[G](\mathbf{0}) = \mathcal{I}(\mathbf{0}) = 0,
	\]
	hence \( \pi(0) = 0 \). Now let \( \mathbf{n} = \mathbf{u} \in \mathbb{Z}_b^D \); then \( \mathbf{u}_0 = \mathbf{u} \) and \( \mathbf{u}_s = \mathbf{0} \) for \( s \ge 1 \). Since \( \mathcal{L}(\mathbf{0}) = 0 \) and \( \pi(0) = 0 \), all terms with \( s \ge 1 \) vanish in both expansions, and the assumption gives
	\[
	\pi(\mathcal{L}(\mathbf{u})) = T_r[G](\mathbf{u}) = \mathcal{I}(\mathbf{u}) = \mathcal{L}(\mathbf{u}) \qquad \text{for all } \mathbf{u} \in \mathbb{Z}_b^D.
	\]
	Since \( \mathcal{L} \colon \mathbb{Z}_b^D \to \mathbb{Z}_B \) is a bijection, \( \pi(j) = j \) for all \( j \in \mathbb{Z}_B \); that is, \( \pi \) is the identity.
\end{proof}

Thus Z-order indexing arises from exactly one hypercube generator, the identity, and it admits the following axial decomposition.

\begin{corollary}[Hypercube Decomposition]
	\label{cor:hypercube_decomposition}
	For the identity permutation on a \( D \)-dimensional hypercube generator of side length \( b \), the recursive mapping satisfies the axial identity
	\[
	T_r[G](\mathbf{n}) = \sum_{i=1}^D b^{D-i} \mathcal{M}_{b,B}(n_i),
	\]
	where \( \mathcal{M}_{b,B} \) is the \( (b,B) \)-Moser--de Bruijn sequence defined by
	\[
	\mathcal{M}_{b,B}(n) = \sum_{s \ge 0} u_s B^s \qquad \text{for } n = \sum_{s \ge 0} u_s b^s \quad (u_s \in \mathbb{Z}_b).
	\]
	This sequence generalizes the classical Moser--de Bruijn sequence, which corresponds to the specific case \( D=2 \) and \( b=2 \) (so \( B=4 \)).
\end{corollary}

\begin{proof}
	By Theorem~\ref{thm:interleaving_equivalence}, \( T_r[G](\mathbf{n}) = \mathcal{I}(\mathbf{n}) \). Expanding the definition of \( \mathcal{I}(\mathbf{n}) \) and exchanging the order of summation yields
	\[
	\mathcal{I}(\mathbf{n}) = \sum_{s \ge 0} \sum_{i=1}^D u_{s,i} b^{D-i} B^s = \sum_{i=1}^D b^{D-i} \sum_{s \ge 0} u_{s,i} B^s = \sum_{i=1}^D b^{D-i} \mathcal{M}_{b,B}(n_i). \qedhere
	\]
\end{proof}

The coordinate vector \( \mathbf{n} \) is recovered from an index \( N \in \mathbb{Z}_{B^r} \) by digit de-interleaving: by the second expression for \( \mathcal{I} \) in Definition~\ref{def:interleaving}, the base-\( b \) digit of \( N \) in position \( Ds+D-i \) is \( u_{s,i} \), so \( n_i \) is read off from the base-\( b \) digits of \( N \) in positions \( j \equiv D-i \pmod{D} \). For \( D = 2 \) this recovers the unique additive representations studied by Shevelev~\cite{Shevelev2008}.

\section{Rank of the Recursive Matrix in Dimension Two}
\label{sec:rank_2d}

In this section we specialize to dimension $D = 2$, writing $(b_1, b_2) = (h, w)$ with $h, w \ge 2$ and $B = hw$. A tensor $G \in \mathbb{R}^{h \times w}$ is then an $h \times w$ matrix, and by~\eqref{eq:d_dim_kronecker_form} its recursive matrix $T_r[G] \in \mathbb{R}^{h^r \times w^r}$ has the closed Kronecker form
\[
T_r[G] = \sum_{s=0}^{r-1} (hw)^s\, J_{h^{r-1-s} \times w^{r-1-s}} \otimes G \otimes J_{h^s \times w^s}.
\]

\begin{proposition}[Rank of Additively Separable Generators]
	\label{prop:rank_invariance}
	Let \( G \) be an \( h \times w \) (\( h, w \ge 2 \)) additively separable generator defined by a permutation \( \pi \) of \( \{0, \dots, hw-1\} \) with \( \pi(0) = 0 \). Then \( \operatorname{rank}(G) = 2 \).
\end{proposition}

\begin{proof}
	By the definition of additive separability~\eqref{eq:d_dim_additive_separability}, each entry \( G_{u,v} \) for \( u \in \mathbb{Z}_h \) and \( v \in \mathbb{Z}_w \) is given by \( G_{u,v} = \pi(uw) + \pi(v) \). We can therefore represent \( G \) as the sum of two rank-1 matrices:
	\[
	G = \mathbf{c}\mathbf{1}_w^T + \mathbf{1}_h\mathbf{r}^T,
	\]
	where \( \mathbf{c} = (\pi(0), \pi(w), \dots, \pi((h-1)w))^T \) is the first column of \( G \), \( \mathbf{r} = (\pi(0), \pi(1), \dots, \pi(w-1))^T \) is its first row, and \( \mathbf{1}_n \) denotes the all-ones vector of length \( n \).
	
	Hence \( \operatorname{rank}(G) \le 2 \). Since the entries of \( \mathbf{c} \) are distinct and \( h \ge 2 \), the vectors \( \mathbf{c}, \mathbf{1}_h \) are linearly independent, and likewise \( \mathbf{r}, \mathbf{1}_w \). Writing \( G = (\mathbf{c}\ \ \mathbf{1}_h)(\mathbf{1}_w\ \ \mathbf{r})^T \) as a product of an \( h \times 2 \) matrix of rank \( 2 \) and a \( 2 \times w \) matrix of rank \( 2 \) gives \( \operatorname{rank}(G) = 2 \).
\end{proof}

\noindent The converse of Proposition~\ref{prop:rank_invariance} fails in general: the generator $G = \bigl(\begin{smallmatrix} 0 & 1 \\ 3 & 2 \end{smallmatrix}\bigr)$ has $\operatorname{rank}(G) = 2$ but is not additively separable.

We now determine the rank of $T_r[G]$ for arbitrary $G \in \mathbb{R}^{h \times w}$. Let $D_h$ be the $(h-1) \times h$ difference matrix referenced to the first coordinate,
\begin{equation*}
	D_h =
	\begin{pmatrix}
		-1 & 1 & 0 & \cdots & 0 \\
		-1 & 0 & 1 & \cdots & 0 \\
		\vdots & \vdots & \vdots & \ddots & \vdots \\
		-1 & 0 & 0 & \cdots & 1
	\end{pmatrix},
\end{equation*}
and let $D_w$ be the analogous $(w-1) \times w$ matrix. For $G \in \mathbb{R}^{h \times w}$, the $(h-1)\times(w-1)$ \emph{interaction matrix} is
\begin{equation*}
	E(G) = D_h G D_w^T.
\end{equation*}

\begin{lemma}[Vanishing of the Interaction Matrix]
	\label{lem:interaction_matrix}
	Let $G \in \mathbb{R}^{h \times w}$. Its interaction matrix vanishes,
	$E(G) = \mathbf{0}$, if and only if
	\[
	G_{u,v} = G_{u,0} + G_{0,v} - G_{0,0}
	\qquad \text{for all } (u,v) \in \mathbb{Z}_h \times \mathbb{Z}_w.
	\]
	In particular, when $G$ is a generator with $\pi(0) = 0$, we have $E(G) = \mathbf{0}$ if and only if
	$G$ is additively separable.
\end{lemma}

\begin{proof}
	By the definition of the differencing matrices $D_h$ and $D_w$, the entry at
	row $u \in \{1, \dots, h-1\}$ and column $v \in \{1, \dots, w-1\}$ of the
	interaction matrix $E(G)$ is the two-dimensional cross-difference
	\[
	E(G)_{u,v} = G_{u,v} - G_{u,0} - G_{0,v} + G_{0,0}.
	\]
	Consequently, $E(G) = \mathbf{0}$ if and only if
	$G_{u,v} = G_{u,0} + G_{0,v} - G_{0,0}$ holds for all
	$(u,v) \in \mathbb{Z}_h \times \mathbb{Z}_w$ (the identity holds trivially when $u=0$ or $v=0$).
	When $G$ is a generator with $\pi(0) = G_{0,0} = 0$, this identity reduces to
	$G_{u,v} = G_{u,0} + G_{0,v}$, which is the definition of additive separability,
	$\pi(uw+v)=\pi(uw)+\pi(v)$.
\end{proof}

\begin{lemma}[Bordered Direct Sums]
	\label{lem:bordered_sum}
	Let $r \ge 1$, $W\in\mathbb R^{p\times q}$, $\mathbf u\in\mathbb R^{p}$,
	$\mathbf v\in\mathbb R^{q}$, $\gamma\in\mathbb R$, and let
	$\lambda_0,\dots,\lambda_{r-1}$ be nonzero reals with
	$\sigma=\sum_{s=0}^{r-1}\lambda_s\neq0$. Put
	$\boldsymbol\lambda=(\lambda_0,\dots,\lambda_{r-1})^{T}$,
	$\Lambda=\operatorname{diag}(\boldsymbol\lambda)$, and
	\[
	N_r=\begin{pmatrix}
		\sigma\gamma & \boldsymbol\lambda^{T}\otimes\mathbf v^{T}\\
		\boldsymbol\lambda\otimes\mathbf u & \Lambda\otimes W
	\end{pmatrix},
	\qquad
	N_1=\begin{pmatrix}\gamma&\mathbf v^{T}\\ \mathbf u&W\end{pmatrix}.
	\]
	Then $\operatorname{rank}N_r=\operatorname{rank}N_1+(r-1)\operatorname{rank}W$.
\end{lemma}

\begin{proof}
	Dividing $N_r$ by $\sigma$ replaces $\boldsymbol\lambda$ by
	$\boldsymbol\lambda/\sigma$, so we may assume $\sigma=1$. Choose an invertible
	$R\in\mathbb R^{r\times r}$ whose first row is $\mathbf 1^{T}$ and whose
	remaining rows span $\boldsymbol\lambda^{\perp}$; this is possible because
	$\mathbf 1^{T}\boldsymbol\lambda=1\neq0$, and it gives
	$R\boldsymbol\lambda=\mathbf e_0$. Set $R'=R^{-T}\Lambda^{-1}$; then
	$R'\boldsymbol\lambda=R^{-T}\mathbf 1=\mathbf e_0$ (since
	$R^{T}\mathbf e_0=\mathbf 1$) and $R\Lambda R'^{T}=I_r$. By the mixed-product
	property,
	\[
	\begin{pmatrix}1&\\&R\otimes I_p\end{pmatrix}
	N_r
	\begin{pmatrix}1&\\&R'\otimes I_q\end{pmatrix}^{T}
	=\begin{pmatrix}
		\gamma & \mathbf e_0^{T}\otimes\mathbf v^{T}\\
		\mathbf e_0\otimes\mathbf u & I_r\otimes W
	\end{pmatrix},
	\]
	which is directly the block-diagonal direct sum
	$N_1\oplus W\oplus\cdots\oplus W$ with $r-1$ copies of $W$. Since
	invertible transformations preserve rank, the claim follows.
\end{proof}

\begin{lemma}[Reduction to a Bordered Direct Sum]
	\label{lem:reduction}
	Let $G \in \mathbb{R}^{h\times w}$, $B=hw$, $r\ge1$, and let $P_h,P_w$ be the unit
	lower triangular matrices whose first row is $\mathbf e_0^{T}$ and whose
	remaining rows form $D_h$ and $D_w$, respectively. Write
	\[
	\widetilde G=P_hGP_w^{T}=
	\begin{pmatrix} c & \mathbf g_{\mathrm{row}}^{T}\\ \mathbf g_{\mathrm{col}} & E(G)\end{pmatrix},
	\]
	where $c=G_{0,0}$, $\mathbf g_{\mathrm{row}}(v)=G_{0,v}-c$ ($1\le v<w$), and
	$\mathbf g_{\mathrm{col}}(u)=G_{u,0}-c$ ($1\le u<h$). Then
	$P_h^{\otimes r}\,T_r[G]\,(P_w^{\otimes r})^{T}$, after deletion of its zero
	rows and columns, equals the matrix $N_r$ of Lemma~\ref{lem:bordered_sum} with
	$W=E(G)$, $\mathbf u=\mathbf g_{\mathrm{col}}$, $\mathbf v=\mathbf g_{\mathrm{row}}$, $\gamma=c$, and
	$\lambda_s=B^s$.
\end{lemma}

\begin{proof}
	Since $P_h\mathbf 1_h=\mathbf e_0$ and $P_w\mathbf 1_w=\mathbf e_0$, we have
	$P_hJ_{h\times w}P_w^{T}=\mathbf e_0\mathbf e_0^{T}$, and the mixed-product
	property applied to the closed Kronecker form~\eqref{eq:d_dim_kronecker_form} gives
	\[
	P_h^{\otimes r}\,T_r[G]\,(P_w^{\otimes r})^{T}
	=\sum_{s=0}^{r-1}B^s\,
	(\mathbf e_0\mathbf e_0^{T})^{\otimes(r-1-s)}
	\otimes\widetilde G\otimes
	(\mathbf e_0\mathbf e_0^{T})^{\otimes s}.
	\]
	
	Index rows by base-$h$ digit vectors $\mathbf a = (a_{r-1},\dots,a_0)\in\mathbb Z_h^{\,r}$ and columns by base-$w$ digit vectors $\mathbf d = (d_{r-1},\dots,d_0)\in\mathbb Z_w^{\,r}$, and for $0\le s<r$ write $\boldsymbol\delta_s$ for the digit vector with $1$ in significance position $s$ ($s=0$ least significant) and $0$ elsewhere.
	
	The $s$-th term is supported on the rows with
	$a_t=0$ for $t\neq s$ and the columns with $d_t=0$ for $t\neq s$, where it
	equals $B^s\widetilde G_{a_s,d_s}$. Hence all rows other than $\mathbf 0$ and
	$u\boldsymbol\delta_s$ ($0\le s<r$, $1\le u<h$) vanish, likewise for columns, and in
	the surviving rows and columns the entry at $(\mathbf 0,\mathbf 0)$ is
	$c\sum_{s=0}^{r-1}B^s$, the entry at $(\mathbf 0,v\boldsymbol\delta_s)$ is
	$B^s\mathbf g_{\mathrm{row}}(v)$, the entry at $(u\boldsymbol\delta_s,\mathbf 0)$ is
	$B^s\mathbf g_{\mathrm{col}}(u)$, the entry at $(u\boldsymbol\delta_s,v\boldsymbol\delta_s)$ is
	$B^sE(G)_{u,v}$, and the entry at $(u\boldsymbol\delta_s,v\boldsymbol\delta_{s'})$ with
	$s\neq s'$ is $0$. Ordering the surviving indices lexicographically as $\mathbf 0;(s,u)_{s,u}$ and
	$\mathbf 0;(s,v)_{s,v}$ gives $N_r$.
\end{proof}

\begin{theorem}[Exact Rank of the Recursive Matrix]
	\label{thm:exact_rank}
	Let $G \in \mathbb{R}^{h\times w}$ ($h,w\ge2$) with interaction matrix
	$E(G)=D_hGD_w^{T}$. Then for every $r\ge1$,
	\begin{equation}
		\label{eq:exact_rank_formula}
		\operatorname{rank}\bigl(T_r[G]\bigr)
		=\operatorname{rank}(G)+(r-1)\operatorname{rank}\bigl(E(G)\bigr).
	\end{equation}
	Equivalently, $T_r[G]$ satisfies the one-step recursion
	\[
	\operatorname{rank}\bigl(T_{r+1}[G]\bigr)
	=\operatorname{rank}\bigl(T_r[G]\bigr)+\operatorname{rank}\bigl(E(G)\bigr)
	\qquad \text{for all } r\ge1.
	\]
\end{theorem}

\begin{proof}
	By Lemma~\ref{lem:reduction}, $\operatorname{rank}T_r[G]=\operatorname{rank}N_r$
	with $W=E(G)$ and $N_1=\widetilde G$; the hypotheses of
	Lemma~\ref{lem:bordered_sum} hold since $\lambda_s=B^s>0$. Hence
	$\operatorname{rank}T_r[G]=\operatorname{rank}\widetilde G+(r-1)\operatorname{rank}E(G)$,
	and $\operatorname{rank}\widetilde G=\operatorname{rank}G$ because $P_h,P_w$
	are invertible.
\end{proof}

\begin{corollary}[Bounds on Recursive Rank Expansion]
	\label{cor:rank_bounds}
	Let $G \in \mathbb{R}^{h\times w}$. Then, for all $r\ge1$,
	\[
	\operatorname{rank}(G)\;\le\;\operatorname{rank}(T_r[G])\;\le\;r\operatorname{rank}(G),
	\]
	with the following characterizations:
	\begin{enumerate}
		\item Equality holds on the left for all $r$ if and only if $E(G)=\mathbf 0$
		(equivalently, when $G$ is a generator with $\pi(0)=0$, if and only if $G$ is additively separable).
		\item Equality holds on the right for all $r$ if and only if
		$\operatorname{rank}E(G)=\operatorname{rank}G$.
		\item If $E(G)\neq\mathbf 0$ (in particular, if $G$ is a generator with $\pi(0)=0$ that is not
		additively separable), then $\operatorname{rank}E(G)\ge1$ so that
		\[
		\operatorname{rank}(T_r[G])\;\ge\;\operatorname{rank}(G)+r-1,
		\]
		with equality for all $r$ if and only if $\operatorname{rank}E(G)=1$.
	\end{enumerate}
\end{corollary}

\begin{proof}
	This follows from~\eqref{eq:exact_rank_formula} of Theorem~\ref{thm:exact_rank} and
	$0\le\operatorname{rank}E(G)\le\operatorname{rank}G$ (the latter because
	$E(G)$ is a submatrix of $P_hGP_w^{T}$). The characterization of
	$\operatorname{rank}E(G)=0$ is Lemma~\ref{lem:interaction_matrix}.
\end{proof}

\begin{corollary}[Rank Invariance of Additively Separable Generators]
	\label{cor:sep_rank_invariance}
	Let $G$ be an $h \times w$ zero-fixing generator ($\pi(0) = 0$). The following are equivalent:
	\begin{enumerate}
		\item $G$ is additively separable;
		\item $\operatorname{rank}\bigl(T_r[G]\bigr) = 2$ for all $r \ge 1$;
		\item $\operatorname{rank}\bigl(T_2[G]\bigr) = 2$.
	\end{enumerate}
\end{corollary}

\begin{proof}
	If $G$ is additively separable, then $\operatorname{rank}(G) = 2$ by Proposition~\ref{prop:rank_invariance} and $E(G) = \mathbf{0}$ by Lemma~\ref{lem:interaction_matrix}, so~\eqref{eq:exact_rank_formula} gives $\operatorname{rank}(T_r[G]) = 2$ for all $r \ge 1$. Conversely, suppose $\operatorname{rank}(T_2[G]) = 2$. Since $G_{0,0} = 0$ and the entries $G_{0,1}, G_{1,0}$ are nonzero, the leading $2 \times 2$ minor $-G_{0,1}G_{1,0}$ of $G$ is nonzero, so $\operatorname{rank}(G) \ge 2$. Then~\eqref{eq:exact_rank_formula} with $r = 2$ gives $\operatorname{rank}(E(G)) = 2 - \operatorname{rank}(G) \le 0$, so $E(G) = \mathbf{0}$ and $G$ is additively separable by Lemma~\ref{lem:interaction_matrix}.
\end{proof}

\begin{remark}[Linear Growth and Border Defect]
	\label{rem:border_defect}
	Theorem~\ref{thm:exact_rank} shows that the rank of $T_r[G]$ grows linearly
	in the recursion level $r$, with slope $\operatorname{rank}E(G)$, in contrast
	to the exponential growth of the matrix size $h^r\times w^r$. Since $E(G)$ is
	obtained from $\widetilde G=P_hGP_w^{T}$ by deleting its first row and first
	column, the border defect
	$\delta(G)=\operatorname{rank}(G)-\operatorname{rank}(E(G))\in\{0,1,2\}$
	measures how much of the rank of $G$ is carried by its first row and column
	rather than by the interaction matrix. All three regimes of Corollary~\ref{cor:rank_bounds} are attained by zero-fixing generators:
	$G_1 = \bigl(\begin{smallmatrix} 0 & 1 \\ 2 & 3 \end{smallmatrix}\bigr)$ has $E(G_1) = (0)$, $\delta(G_1) = 2$, and constant rank $\operatorname{rank}(T_r[G_1]) = 2$;
	$G_2 = \bigl(\begin{smallmatrix} 0 & 1 \\ 3 & 2 \end{smallmatrix}\bigr)$ has $E(G_2) = (-2)$, $\delta(G_2) = 1$, and $\operatorname{rank}(T_r[G_2]) = r + 1$;
	and $G_3 = \bigl(\begin{smallmatrix} 0 & 5 & 7 \\ 4 & 1 & 3 \\ 8 & 2 & 6 \end{smallmatrix}\bigr)$ has its third row equal to twice its second row (hence $\operatorname{rank}(G_3) = 2$) and $\det E(G_3) = -16 \neq 0$ (hence $\operatorname{rank}(E(G_3)) = 2$, $\delta(G_3) = 0$, and $\operatorname{rank}(T_r[G_3]) = 2r$).
\end{remark}

\begin{remark}[Invariance of Rank Expansion under Affine and Dihedral Transformations]
	Combining Proposition~\ref{prop:generalized_digit_wise_transformations} with Theorem~\ref{thm:exact_rank} clarifies how the rank expansion behaves under natural transformations of $G$:
	\begin{enumerate}
		\item \emph{Dihedral invariance ($h=w=b$):} Since $H_2 = D_4$, Proposition~\ref{prop:generalized_digit_wise_transformations}(2) implies that $T_r[\phi(G)]$ is obtained from $T_r[G]$ by permuting rows and columns and possibly transposing. Hence $\operatorname{rank}(T_r[G])$ and the singular values of $T_r[G]$ are $D_4$-invariant for every $r$, and therefore so is $\operatorname{rank}(E(G)) = \operatorname{rank}(T_2[G]) - \operatorname{rank}(T_1[G])$ by Theorem~\ref{thm:exact_rank}, even though $E(G)$ itself is defined relative to the corner cell $(0,0)$.
		\item \emph{Affine rescaling:} For $G' = aG + cJ_{h \times w}$ with $a \neq 0$, the differencing operators annihilate $J_{h \times w}$, so $E(G') = D_h G' D_w^T = a E(G)$ and $\operatorname{rank}(E(G')) = \operatorname{rank}(E(G))$. By Theorem~\ref{thm:exact_rank}, the \emph{slope} $\operatorname{rank}(E(G))$ of the linear rank expansion is invariant under affine rescaling, whereas the \emph{intercept} $\operatorname{rank}(G')$ can differ from $\operatorname{rank}(G)$ by at most $1$.
	\end{enumerate}
\end{remark}

\begin{remark}[Matricizations in Higher Dimensions]
	\label{rem:matricization}
	For $D \ge 3$, up to row and column permutations, every matricization (unfolding) of $T_r[G]$ obtained by grouping any nonempty proper subset of the axes as row indices coincides with the two-dimensional recursive matrix $T_r[G']$ of the corresponding matricization $G'$ of $G$ (grouping the mixed-radix digits of the row axes and of the column axes at each level $s$ is a relabeling of rows and columns), so its rank is given by Theorem~\ref{thm:exact_rank}. A general analysis of higher-dimensional tensor rank for $T_r[G]$ ($D \ge 3$) lies beyond the scope of the present paper.
\end{remark}


\section*{Conclusion}

We have analyzed the $D$-dimensional block-recursive operator $T_r[G]$ across arbitrary dimensions $D \ge 2$ and mixed radices $\mathbf{b} = (b_1, \dots, b_D)$. For zero-fixing permutation generators, the axial projections $\mathcal{M}^{(i)}$ form $b_i$-regular modifications of the Moser--de Bruijn sequence with growth $\Theta(n^{\log_{b_i} B})$ and Mahler-type product generating functions, and $T_r[G]$ recovers $D$-way digit interleaving if and only if $G$ is the identity hypercube. Global additive decoupling is equivalent to $D$-additive separability of the generator, whose enumeration reduces via canonical $\mathbf{b}$-tiling tuples to ordered factorizations and multivariate Smirnov words, yielding the strict four-tier generator hierarchy $\mathcal{S}_4(\mathbf{b}) \subsetneq \mathcal{S}_3(\mathbf{b}) \subsetneq \mathcal{S}_2(\mathbf{b}) \subsetneq \mathcal{S}_1(\mathbf{b})$. In dimension $D = 2$, the bordered direct-sum reduction establishes the exact linear rank law $\operatorname{rank}(T_r[G]) = \operatorname{rank}(G) + (r-1)\operatorname{rank}(E(G))$ for every real matrix $G \in \mathbb{R}^{h \times w}$, characterizing additive separability of zero-fixing generators by rank invariance ($\operatorname{rank}(T_r[G]) = 2$ for all $r \ge 1$).

Several natural directions remain open. First, while every matricization of $T_r[G]$ for $D \ge 3$ obeys Theorem~\ref{thm:exact_rank}, determining the exact tensor rank (CP rank) of $T_r[G]$ in dimensions $D \ge 3$ remains open. Second, replacing the triangular matrices $P_h, P_w$ of Lemma~\ref{lem:reduction} by orthogonal matrices with first rows $h^{-1/2}\mathbf{1}_h^T$ and $w^{-1/2}\mathbf{1}_w^T$ reduces $T_r[G]$ to an orthogonally equivalent bordered block-diagonal matrix; this invites a detailed study of the asymptotic singular-value ladders, conditioning, and (for $h=w$) eigenvalue distributions of $T_r[G]$ as $r \to \infty$ for structured families of generators $G \in \mathbb{R}^{h \times w}$.
Finally, the axis--tiling correspondence and Smirnov-word enumeration invite extension to non-bijective or signed digit sets, in the spirit of generalized additive systems~\cite{HuxleyLettingtonSchmidt2019}.

\section*{Acknowledgments}

During the preparation of this manuscript, the author used AI-based tools (including Google Gemini, December 2026) for language polishing, LaTeX formatting checks, and independent computational verification of numerical tables. All mathematical results, proofs, and final wording were authored and verified by the author, who takes full responsibility for the content of this paper.

\bigskip

\noindent E-mail: \texttt{putievskiy@gmail.com}.

\end{document}